\documentclass[11pt]{amsart}

\usepackage{amsmath,mathtools}
\usepackage{amsmath, amsthm, amssymb, amsfonts, enumerate}
\usepackage{graphicx}
\usepackage{float}
\usepackage{natbib}
\usepackage[dvipsnames]{xcolor}
\usepackage[colorlinks=true,linkcolor=blue,citecolor=blue,urlcolor=blue]{hyperref}
\usepackage{color}
\usepackage{geometry}
\usepackage{caption}
\usepackage{booktabs}
\graphicspath{ {./Figures/} }

\newtheorem{theorem}{Theorem}[section]
\newtheorem{remark}[theorem]{Remark}
\newtheorem{assumption}[theorem]{Assumption}
\newtheorem{lemma}[theorem]{Lemma}
\newtheorem{proposition}[theorem]{Proposition}
\newtheorem{corollary}[theorem]{Corollary}
\newtheorem{definition}[theorem]{Definition}
\newtheorem{example}[theorem]{Example}

\definecolor{chgcolor}{rgb}{0.93,0.42,0.0}

\def\A{\mathcal{A}}
\def\E{\mathbb{E}}
\def\P{\mathbb{P}}
\def\R{\mathbb{R}}
\def\F{\mathbb{F}}

\def\eps{\varepsilon}
\def\fl{\mathfrak{l}}
\def\fr{\mathfrak{r}}
\def\I{\mathcal{I}}

\renewcommand{\hat}{\widehat}

\title[Barrier strategies in singular control]{Barrier strategies in discounted and ergodic singular control problems}

\author[Saarinen]{Harto Saarinen}

\address{H.~Saarinen: Department of Economics, Turku School of Economics, University of Turku, FI-20014 Turun yliopisto, Finland}
\email{\href{mailto:hoasaa@utu.fi}{hoasaa@utu.fi}}

\date{\today}

\date{\today}

\numberwithin{equation}{section}

\begin{document}

\begin{abstract}
    We study a class of one-sided stochastic control problems where an agent can push down the process using a singular control. We consider maximisation of an expected discounted criterion and an expected ergodic criterion, where the payoff equals the amount of control used. Our approach relies on the classical theory of one-dimensional diffusions, which allows us to explicitly characterise the thresholds and value functions of barrier (local-time reflection) policies. We find necessary and sufficient conditions for the optimality of the barrier policies under very general assumptions. Moreover, we establish the Abelian limit connecting the discounted and ergodic values even in cases where barrier strategies are not optimal. Lastly, we illustrate our results by studying examples where the barrier policies fail to be optimal. 
\end{abstract}

\maketitle



\section{Introduction}

Singular stochastic control problems where an agent pushes down a randomly evolving state and is rewarded proportionally to the amount of control used are among the most classical problems of stochastic control. In mathematical finance these problems are studied as optimal dividend problems, in mathematical biology as optimal harvesting problems, and in operations research as control of storage systems. When the state evolves as a one-dimensional diffusion, one typically expects a \emph{barrier policy} to be optimal. Under such a policy, the state is kept below a threshold $y$ by pushing it down by the minimal amount needed to reflect it at $y$.

For one-dimensional diffusions, the optimality of barrier policies has mostly been established under \emph{sufficient} conditions. These conditions are often given in the form that the net appreciation rate of the state is single-peaked. The aim of the present work is to find conditions for a general one-dimensional diffusion that are \emph{necessary and sufficient} for the optimality of a barrier policy for discounted and ergodic problems. 

\subsection{Our results}

Let $X$ be a one-dimensional diffusion on $\I = (\fl, \fr)$, where $-\infty < \mathfrak{l} < \mathfrak{r} \leq \infty$, with drift $b$ and volatility $\sigma$. We consider the discounted problem
\begin{equation*}
    V_r(x) = \sup_{\nu} \E_x \Big[\int_{[0,\tau^\nu]} e^{-rt}\, d\nu_t \Big], \tag{D}
\end{equation*}
and the ergodic problem
\begin{equation*}
    \beta(x) = \sup_{\nu}\limsup_{T \to \infty}\frac{1}{T} \, \E_x[\nu_T], \tag{E}
\end{equation*}
where $\nu$ is a nondecreasing control and $\tau^\nu$ is the time at which the controlled state reaches $\mathfrak{l}$. 

\smallskip
\noindent
{\it The discounted problem.}
Let $\theta_r(x) := b(x) - r(x-\fl)$ denote the net appreciation rate and $\psi_r$ the increasing fundamental solution of $(\mathcal{G}-r)u=0$, where $\mathcal{G}$ is the generator of $X$. We show that the barrier policy at $y^*$ is optimal for every initial state if and only if
\begin{enumerate}
    \item[(D1)] $\psi_r'(y^*) = \min_{x \in \I} \psi_r'(x)$, and
    \item[(D2)] $\theta_r(x) \leq \theta_r(y^*)$ for all $x \in [y^*,\fr)$.
\end{enumerate}
Condition (D1) ensures that reflection at $y^*$ is optimal for every $x \leq y^*$. Given (D1), the same policy is optimal for every $x > y^*$ if and only if (D2) holds. These conditions contain the classical sufficient conditions, in which $\theta_r$ is single-peaked. Moreover, we show that immediate liquidation is optimal if and only if $\theta_r \leq 0$ on $\I$. Our examples illustrate what can happen when either condition (D1) or (D2) fails (Examples~\ref{ex:counter} and \ref{ex:Allee}).

\smallskip
\noindent
{\it The ergodic problem.}
Let $S$ denote the scale function and $m$ the speed measure of $X$. We show that a barrier policy at $y_0$ is optimal for every initial state if and only if
\begin{enumerate}
    \item[(E1)] $\kappa(y_0)=\max_{y \in \I} \kappa(y)$, where $\kappa(y) := \dfrac{1}{S'(y)m((\fl, y))}$.
\end{enumerate}
Here $\kappa(y)$ is the ergodic yield of the barrier policy at $y$, so that (E1) states that $y_0$ is the best barrier. Our Example~\ref{ex:CIR} shows that if $\kappa$ does not attain its supremum, a time-dependent barrier can be optimal.

\smallskip
\noindent
{\it The Abelian limit.}
Under the assumptions of the ergodic problem, we show that the value of the discounted problem converges to the value of the ergodic problem in the Abelian sense, i.e. $rV_r \to \beta$ as $r \downarrow 0$. The convergence holds uniformly on compact subsets of $\I$, and we do not assume that either problem is solved by a barrier policy. Under mild additional assumptions, we then show that the optimal barriers of the discounted problem converge to the optimal barrier of the ergodic problem. Example~\ref{ex:logistic} illustrates both limits, and in Example~\ref{ex:BM} the convergence $rV_r \to \beta$ still holds although the optimal discounted barriers tend to infinity.

\subsection{Related literature and contribution}
\label{sec:literature}

Discounted problems of the form (D) arise in the study of optimal dividend payments (see, e.g., \cite{AsmussenTaksar1997, GerberShiu2004} and the surveys \cite{AlbrecherThonhauser2009, Avanzi2009}) and optimal harvesting (see, e.g., \cite{Ludwig1980, Alvarez1998, AlvarezShepp1998, LunguOksendal1997}). For more general one-sided singular control problems for diffusions, we refer to \cite{Alvarez2001, BayraktarEgami2008, AlvarezMatomaki2017, Ferrari2019}.

Closest to our work for the discounted problem are \cite{ShreveLehoczkyGaver1984, Matomaki2015}. In \cite{ShreveLehoczkyGaver1984} the authors consider a diffusion killed at $\fl = 0$ with a terminal payment upon killing. However, they assume that the drift satisfies $b' \leq r$, which implies (D2) for every barrier. In their example, where this assumption is relaxed, the policy described for the reflection problem involves both upward and downward controls. The work of \cite{Matomaki2015} characterises the value near the lower boundary in terms of the maximisers of $g/\psi_r'$, where $g$ is the marginal reward of control. For $g = 1$ these maximisers are exactly the minimisers in (D1). Their results are obtained for controls that keep the state bounded from above. For spectrally negative L\'evy processes, a similar optimality criterion involves the derivative of the scale function and a generator inequality above the barrier (see \cite{AvramPalmowskiPistorius2007, AvramPalmowskiPistorius2015, Loeffen2008}).

Our contribution is to characterise when this local optimality extends to the whole state space. In the present work, reflection at any such minimiser $y^*$ is optimal for $x \leq y^*$, without any boundedness restrictions on the state, and the same policy is also optimal for all $x>y^*$ if and only if (D2) holds. Thus, given (D1), the pointwise bound on $b'$ in \cite{ShreveLehoczkyGaver1984} can be replaced by the milder condition (D2) even for more general boundary behaviour. In particular, $\theta_r$ may increase above $y^*$ provided it never goes above $\theta_r(y^*)$. Examples in which a single barrier is suboptimal for a state-dependent marginal reward are given in \cite{Jonsson2024, JuncaMorenoFrancoPerez2024}. In our Example~\ref{ex:counter}, the barrier at the unique minimiser in (D1) is suboptimal with unit marginal reward.

Ergodic singular control problems for one-dimensional diffusions have been studied, amongst others, in \cite{Weerasinghe2002, Alvarez2018, JackZervos2006, KunwaiEtAl2022, AlvarezHening2022, LiangLiuZervos2025}. The works most closely related to (E) are \cite{AlvarezHening2022, LiangLiuZervos2025} on harvesting. The work \cite{AlvarezHening2022} derives the yield $\kappa(y)$ of reflection at $y$ and obtains a unique optimal barrier. In \cite{LiangLiuZervos2025} a running payoff and a state-dependent marginal reward are added. However, with zero running payoff and unit marginal reward, both of these works require that the drift is single-peaked.

We show that for (E) optimality amongst barrier policies is equivalent to optimality amongst all admissible controls. We do not assume that the drift is single-peaked or any condition analogous to (D2). We prove that every maximiser of $\kappa$ yields an optimal policy, and even if no maximiser exists, the supremum of the barrier yields is equal to the ergodic value. 

Abelian limit theorems connecting discounted and ergodic singular control problems go back to \cite{Karatzas1983}. Later contributions include, amongst others, \cite{Weerasinghe2007, AlvarezHening2022, KunwaiEtAl2022, LempaSaarinen2022, LiangLiuZervos2025}. However, in most of these works, the proof of the Abelian limit relies on the existence of optimal barriers. We prove that $rV_r$ converges to $\beta$ locally uniformly as $r \downarrow 0$, even when neither problem admits an optimal barrier. In Example~\ref{ex:CIR}, no discounted optimal control exists, yet the Abelian limit holds. Under mild additional assumptions, we then use convergence of the values to establish convergence of the optimal barriers.

\subsection{Organisation of the paper}

In Section~\ref{sec:framework} we introduce the stochastic model and the control problems. In Sections~\ref{sec:D} and \ref{sec:E} we study the discounted and the ergodic problems and find necessary and sufficient conditions for optimality of barrier policies. Then, in Section~\ref{sec:Abelian} we connect the problems through an Abelian limit. Section~\ref{sec:examples} illustrates the results.


\section{Probabilistic framework and the control problems}
\label{sec:framework}

Let $(\Omega, \mathcal{F},\F,\P)$ be a filtered probability space satisfying the usual conditions. The filtration $\F:=(\mathcal{F}_t)_{t \geq 0}$ is the usual augmentation of the filtration generated by a one-dimensional standard Brownian motion $W=(W_t)_{t \geq 0}$.

Consider a one-dimensional diffusion $X$ taking values in $\I:=(\fl,\fr)$, where $-\infty < \fl < \fr \leq \infty$, and satisfying
\begin{equation} \label{Eq:SDE}
    dX_t=b(X_t)\,dt + \sigma(X_t)\,dW_t, \quad X_0=x \in \I,
\end{equation}
until $\zeta := \inf\{t \geq 0 \,: \, X_t \notin \I \}$.

\begin{assumption}
\label{Ass:X}
    The functions $b:\I\to\R$ and $\sigma: \I \to \R$ are locally Lipschitz continuous, and $\sigma(x)>0$ for all $x\in\I$.
\end{assumption}

Under Assumption~\ref{Ass:X}, \eqref{Eq:SDE} has a unique strong solution up to $\zeta$, and $X$ is a regular diffusion on $\I$.  Local Lipschitz continuity is imposed only to guarantee that the controlled dynamics introduced below also admit unique strong solutions.

Denote by $m$ and $S$ the speed measure and the scale function of $X$, given by
\begin{align} \label{Eq:Sm}
S'(x) := e^{-\mathcal{B}(x)}, \quad m(dx) := m'(x)\,dx, \quad m'(x) := \frac{2 e^{\mathcal{B}(x)}}{\sigma^2(x)},
\quad \mathcal{B}(x) := \int_{c_0}^x \frac{2 b(z)}{\sigma^2(z)}\, dz,
\end{align}
for a fixed reference point $c_0 \in \I$. The infinitesimal generator of $X$ can then be written as
\begin{align} \label{Eq:Generator}
\mathcal{G} := \frac{\sigma^2(x)}{2} \frac{d^2}{dx^2} + b(x)\frac{d}{dx} = \frac{d}{dm} \frac{d}{dS}.
\end{align}
We classify the boundaries of $\I$ following \cite[Ch.~15]{KarlinTaylor1981} and \cite[II.6]{BorodinSalminen}, and assume that they are natural, entrance, exit or regular. Exit and regular boundaries are attainable, whereas natural and entrance boundaries are unattainable from the interior of $\I$.
Recall in particular that $\fl$ is attainable only if $S(\fl+)>-\infty$, and when $S(\fl+)=-\infty$, the boundary $\fl$ is entrance if and only if
\begin{equation} \label{Eq:entrance}
    \int_{\fl}^{c_0} m((\fl,z])\,S'(z)\,dz<\infty .
\end{equation}

\begin{assumption}
\label{Ass:boundary}
The boundaries of $\I$ satisfy the following:
\begin{enumerate}[\rm (i)]
    \item the lower boundary $\fl > -\infty$ is natural, entrance, exit or regular. If $\fl$ is regular, it is killing;
    \item the upper boundary $\fr \leq \infty$ is unattainable, i.e. natural or entrance.
\end{enumerate}
\end{assumption}

Assumption~\ref{Ass:boundary} essentially guarantees that our problems are well-posed. If $\fr = \infty$ were attainable, it is easy to show that the discounted value function would be infinite. 

For $r>0$, let $\psi_r$ (respectively $\varphi_r$) be the unique, up to a multiplicative constant after imposing boundary conditions, increasing (respectively decreasing) positive solution of $(\mathcal{G}-r)u=0$ on $\I$.
Then, for $x\le y$ in $\I$,
\begin{equation} \label{Eq:hitting}
    \E_x\big[e^{-r\tau_y}\big]=\frac{\psi_r(x)}{\psi_r(y)},\quad \tau_y:=\inf\{t\ge0\,:\,X_t=y\},
\end{equation}
where we take $e^{-r\tau_y}=0$ on $\{\tau_y=\infty\}$.

The boundary behaviour of $\psi_r$ at $\fl$ is as follows \cite[II.10]{BorodinSalminen}:
\begin{equation} \label{Eq:psi-boundary}
    \begin{aligned}
        \psi_r(\fl+)&=0 \ \text{ if $\fl$ is natural, exit or killing}, &\quad \psi_r(\fl+)&>0 \ \text{ if $\fl$ is entrance},\\
        \psi_r^+(\fl)&=0 \ \text{ if $\fl$ is natural or entrance}, &\quad \psi_r^+(\fl)&\in(0,\infty) \ \text{ if $\fl$ is exit or regular},
    \end{aligned}
\end{equation}
where $\psi_r^+(\fl):=\lim_{x \downarrow \fl} \psi_r'(x)/S'(x)$ denotes the derivative of $\psi_r$ with respect to the scale function at $\fl$. For $r>0$, we define the \emph{net appreciation rate}
\begin{equation} \label{Eq:theta}
    \theta_r(x) := b(x) - r(x-\fl) = (\mathcal{G} - r) (x - \fl), \quad x\in\I,
\end{equation}
and the function
\begin{equation} \label{Eq:Q}
    Q_r(x) := \frac{\sigma^2(x)}{2 S'(x)}\, \psi_r''(x)=\frac{r\psi_r(x) - b(x)\psi_r'(x)}{S'(x)}, \quad x \in \I.
\end{equation}
Since $\sigma^2 > 0$ and $S' > 0$, the sign of $Q_r$ is the same as the sign of $\psi_r''$. For the ergodic problem, we further introduce
\begin{equation} \label{Eq:kappa}
    M(y):=m((\fl,y))\in(0,\infty], \quad \kappa(y):=\frac{1}{S'(y)M(y)}, \quad y \in \I,
\end{equation}
where we take $\kappa(y) = 0$ if $M(y) = \infty$.

\begin{lemma} \label{lem:identities}
    Suppose that Assumptions~\ref{Ass:X} and \ref{Ass:boundary} hold and let $r > 0$. Then
    \begin{enumerate}[\rm (i)]
        \item $\psi_r \in C^2(\I)$, and for all $x \in \I$,
        \begin{equation} \label{Eq:psiprime}
            \frac{\psi_r'(x)}{S'(x)}=\psi_r^+(\fl)+r\int_{\fl}^{x}\psi_r(z)\,m(dz) > 0;
        \end{equation}
        \item for all $x \in \I$,
        \begin{equation} \label{Eq:psi2}
            \frac{\sigma^2(x)}{2}\,\psi_r''(x) = r\big(\psi_r(x)-(x-\fl)\psi_r'(x)\big) - \theta_r(x)\, \psi_r'(x);
        \end{equation}
        \item if $b\in C^1(\I)$, then $Q_r \in C^1(\I)$ and
        \begin{equation} \label{Eq:Qprime}
            Q_r'(x) = -\theta_r'(x)\,\frac{\psi_r'(x)}{S'(x)}, \quad x \in \I;
        \end{equation}
        \item if $M(y)<\infty$ for all $y \in \I$, then $\kappa \in C^1(\I)$ and
        \begin{equation} \label{Eq:kappaprime}
            \kappa'(y) = \frac{2\kappa(y)}{\sigma^2(y)} \big(b(y) - \kappa(y)\big), \quad y\in\I .
        \end{equation}
    \end{enumerate}
\end{lemma}
\begin{proof}
    \noindent
    (i) Since $b$ and $\sigma$ are continuous, the regularity of $\psi_r$ follows from $\psi_r'' = 2(r\psi_r-b\psi_r')/\sigma^2$.
    By \eqref{Eq:Generator}, $\frac{d}{dx}\frac{\psi_r'(x)}{S'(x)} = r\psi_r(x)m'(x)$. Integrating this expression over $(z,x)$ and letting $z \downarrow \fl$ yields \eqref{Eq:psiprime}, which is positive since $\psi_r > 0$ and $\psi_r^+(\fl) \geq 0$ by \eqref{Eq:psi-boundary}.

    \smallskip
    \noindent
    (ii) Letting $b(x) = \theta_r(x)+r(x-\fl)$ in the equation $\frac{\sigma^2}{2}\psi_r''=r\psi_r-b\psi_r'$ yields the claim.
    
    \smallskip
    \noindent   
    (iii) Differentiating the second expression in \eqref{Eq:Q} and using $S'' = -\frac{2b}{\sigma^2}S'$, we obtain for all $x \in \I$ that
    \begin{align*}
        Q_r'(x) & = \frac{r\psi_r'(x)-b'(x)\psi_r'(x)-b(x)\psi_r''(x)}{S'(x)}+\frac{2b(x)}{\sigma^2(x)}\,\frac{r\psi_r(x)-b(x)\psi_r'(x)}{S'(x)} \\
        &=\frac{r\psi_r'(x)-b'(x)\psi_r'(x)-b(x)\psi_r''(x)}{S'(x)}+\frac{b(x)\,\psi_r''(x)}{S'(x)}=(r-b'(x))\frac{\psi_r'(x)}{S'(x)} = -\theta'_r(x)\frac{\psi_r'(x)}{S'(x)}.
    \end{align*}

    \smallskip
    \noindent
    (iv) Differentiation gives for all $x \in \I$ that
    \begin{equation*}
        \frac{d}{dx} S'(x)M(x) = S''(x)M(x)+S'(x)m'(x)=\frac{2}{\sigma^2(x)}(1-b(x)S'(x)M(x))=\frac{2}{\sigma^2(x)}\big(1-\frac{b(x)}{\kappa(x)}\big).
    \end{equation*}
    Hence, $\kappa'(x)=\frac{2\kappa(x)}{\sigma^2(x)}(b(x)-\kappa(x))$.
\end{proof}

\begin{definition}[Admissible controls] \label{def:adm}
    Consider a process $\nu=(\nu_t)_{t \geq 0}$ with $\nu_{0-} = 0$ which is nonnegative, nondecreasing, right-continuous, and $\F$-adapted. Such a process is called an {\em admissible control} if 
    \begin{equation} \label{Eq:controlled}
        X^\nu_t = x + \int_0^t b(X^\nu_s)\,ds + \int_0^t\sigma(X^\nu_s)\,dW_s - \nu_t, \quad 0 \leq t < \tau^\nu,
    \end{equation}
    admits a unique non-exploding strong solution up to $\tau^\nu := \inf\{t\geq 0 \, : \, X^\nu_t \leq \fl\}$, with $X^\nu_{\tau^\nu} = \fl$ on $\{\tau^\nu < \infty\}$ and $\nu_t = \nu_{\tau^\nu}$ for $t \geq \tau^\nu$. The set of admissible controls is denoted by $\A$.
\end{definition}

For $r>0$, the \emph{discounted problem} is
\begin{equation} \label{Eq:D}
    V_r(x) := \sup_{\nu\in\A}J_r(x;\nu), \quad J_r(x;\nu) := \E_x \Big[\int_{[0,\tau^\nu]} e^{-rt}\,d\nu_t\Big],
\end{equation}
where the integral includes the possible jump $\nu_0$ at time zero. The \emph{ergodic problem} is
\begin{equation} \label{Eq:E}
    \beta(x) := \sup_{\nu\in\A} J_E(x;\nu), \quad J_E(x;\nu) := \limsup_{T \to \infty}\frac{1}{T} \, \E_x[\nu_T].
\end{equation}
We say that a policy $\hat{\nu}$ is optimal for (D) or (E) if $J_r(x;\hat\nu) = V_r(x)$ or $J_E(x;\hat\nu) = \beta(x)$, respectively, for all $x \in \I$.

For $y \in \I$, a \emph{barrier policy} $\nu^{(y)}$ removes the possible excess $(x-y)^+$ at time $t = 0$ and then pushes down the controlled state $X^{(y)}$ by reflecting it at $y$. In other words, $\nu^{(y)}_t = (x-y)^+ + L^y_t$, where $L^y$ is the continuous nondecreasing process with $L^y_0=0$ that increases only when $X^{(y)} = y$ and keeps $X^{(y)} \leq y$. Equivalently, $L^y \, S'(y)$ is the local time of $X^{(y)}$ at $y$ with respect to the speed measure \cite[pp.~21--24]{BorodinSalminen}. The \emph{liquidation policy} $\nu^{(\fl)}$ pushes down the state to $\fl$ at time zero, i.e. $\nu^{(\fl)}_t = x - \fl$ for $t \geq 0$.


\section{The discounted problem}
\label{sec:D}

Throughout this section, Assumptions~\ref{Ass:X} and \ref{Ass:boundary} are in force and $r>0$ is fixed.

\subsection{Barrier policies and verification}

We first compute the value of any barrier policy.

\begin{lemma} \label{lem:barrier-D}
    For every $y \in \I$, the value of the barrier policy $\nu^{(y)}$ is
    \begin{equation} \label{Eq:barrier-value}
        J_r(x;\nu^{(y)}) = V^{(y)}(x) :=
        \begin{cases}
            \dfrac{\psi_r(x)}{\psi_r'(y)}, & x \leq y,\\
            x - y + \dfrac{\psi_r(y)}{\psi_r'(y)}, & x>y.
        \end{cases}
    \end{equation}
    Moreover, $J_r(x; \nu^{(\fl)}) = x-\fl$ for all $x \in \I$.
\end{lemma}
\begin{proof}
    The second claim is immediate. We first note that for $x > y$ the barrier policy removes $x - y$ at $t = 0$ and then proceeds from $y$. Thus, it is enough to consider $x \leq y$. Let $\tau_n := \inf\{t \geq 0 \, : \, X^{(y)}_t \leq \fl + \frac{1}{n} \}$, where $n$ is sufficiently large to guarantee that  $\fl+\frac{1}{n} < x$. Applying It\^o's formula to $e^{-rt}\psi_r(X^{(y)}_t)/\psi_r'(y)$ on $[0, T \wedge \tau_n]$, and using that $\nu^{(y)}$ is continuous and increases only when $X^{(y)}=y$, where $\psi_r'(X^{(y)}_t)/\psi_r'(y)=1$, we obtain
    \begin{equation*}
        \begin{aligned}
            e^{-r(T\wedge\tau_n)}\frac{\psi_r(X^{(y)}_{T\wedge\tau_n})}{\psi_r'(y)}
            ={}& \frac{\psi_r(x)}{\psi_r'(y)}
            + \int_0^{T\wedge\tau_n} e^{-rt}\,\frac{(\mathcal{G}-r)\psi_r(X^{(y)}_t)}{\psi_r'(y)}\,dt \\
            &+ \int_0^{T\wedge\tau_n} e^{-rt}\,\frac{\sigma(X^{(y)}_t)\,\psi_r'(X^{(y)}_t)}{\psi_r'(y)}\,dW_t
            - \int_0^{T\wedge\tau_n} e^{-rt}\,d\nu^{(y)}_t .
        \end{aligned}
    \end{equation*}
    Since $\psi_r'$ and $\sigma$ are bounded on $[\fl + \frac{1}{n}, y]$, the stochastic integral has zero mean, and since $(\mathcal{G}-r)\psi_r = 0$ on $\I$, we get by taking expectations that
    \begin{equation} \label{Eq: BarDIto}
        \E_x \Big[\int_0^{T \wedge \tau_n} e^{-rt} \,d\nu^{(y)}_t \Big] = \frac{\psi_r(x)}{\psi_r'(y)} - \E_x \Big[e^{-r (T \wedge \tau_n)} \frac{\psi_r(X^{(y)}_{T \wedge \tau_n})}{\psi_r'(y)} \Big].
    \end{equation}
    As $\psi_r$ is increasing and $X^{(y)} \leq y$, the last expectation satisfies
    \begin{equation*}
        0 \leq  \E_x \Big[e^{-r (T \wedge \tau_n)} \frac{\psi_r(X^{(y)}_{T\wedge\tau_n})}{\psi_r'(y)} \Big] \leq \frac{\psi_r(\fl+\frac{1}{n})}{\psi_r'(y)}\,\P_x(\tau_n\le T)+e^{-rT}\frac{\psi_r(y)}{\psi_r'(y)}.
    \end{equation*}
    If $\fl$ is natural, exit or killing, then $\psi_r(\fl + \frac{1}{n}) \to 0$ by \eqref{Eq:psi-boundary}. If $\fl$ is entrance, then $\P_x(\tau_n\le T) \to 0$ as $n \to \infty$, since $\fl$ is unattainable for $X^{(y)}$. In both cases, letting first $n \to \infty$ and then $T \to \infty$ in \eqref{Eq: BarDIto}, we get using monotone convergence that $J_r(x;\nu^{(y)}) = \psi_r(x)/\psi_r'(y)$.
\end{proof}

\begin{lemma}[Verification for (D)] \label{lem:verification-D}
Let $V \in C^1(\I)$ be nonnegative and such that $V'$ is locally absolutely continuous with a locally bounded derivative, $V' \geq 1$ on $\I$, and $(\mathcal{G}-r)V \leq 0$ a.e.~on $\I$. Then $V(x) \geq V_r(x)$ for all $x \in \I$.
\end{lemma}
\begin{proof}
    Fix $\nu \in \A$ and $x \in \I$, and let $V(\fl) := V(\fl+)$, which exists since $V$ is increasing. Let $a_n < x < b_n$, $a_n \downarrow \fl$, $b_n \uparrow \fr$ and define $\tau_n := \inf\{t \geq 0 \, :\, X^\nu_t \notin (a_n, b_n) \}$, so that $\tau_n \uparrow \tau^\nu$. By the generalised It\^o's formula and the occupation times formula \cite[Ch.~IV.7]{Protter2005},
    \begin{equation} \label{Eq:ItoVD}
        \begin{aligned}
            e^{-r(T\wedge\tau_n)} V(X^\nu_{T \wedge \tau_n}) & = V(x)+\int_0^{T \wedge \tau_n}e^{-rs} (\mathcal{G}-r) V(X^\nu_s)\,ds + \int_0^{T\wedge\tau_n}e^{-rs} \sigma(X^\nu_s) V'(X^\nu_s)\, dW_s\\
            & -\int_0^{T\wedge\tau_n} e^{-rs}V'(X^\nu_s)\, d\nu^c_s + \sum_{0 \leq s \leq T \wedge \tau_n} e^{-rs} \big(V(X^\nu_s)-V(X^\nu_{s-}) \big),
        \end{aligned}
    \end{equation}
    where $\nu^c$ is the continuous part of $\nu$ and $X^\nu_{0-} = x$. Since $V' \geq 1$ and $V$ is continuous at $\fl$, we have $V(X^\nu_s)-V(X^\nu_{s-}) \leq -\Delta \nu_s$, and hence 
    \begin{equation} \label{Eq:ItoVDhelp}
        -\int_0^{T\wedge\tau_n} e^{-rs}V'(X^\nu_s)\, d\nu^c_s + \sum_{0 \leq s \leq T \wedge \tau_n} e^{-rs} \big(V(X^\nu_s)-V(X^\nu_{s-}) \big) \leq -\int_{[0,T\wedge\tau_n]} e^{-rs} \,d\nu_s.
    \end{equation}
    As $\sigma V'$ is bounded on $[a_n, b_n]$, the stochastic integral in \eqref{Eq:ItoVD} has zero mean. Thus taking expectations in \eqref{Eq:ItoVD}, using \eqref{Eq:ItoVDhelp}, $V \geq 0$, and $(\mathcal{G}-r)V \leq 0$ a.e.~on $\I$, we obtain
    \begin{equation*}
        \E_x \Big[\int_{[0,T\wedge\tau_n]} e^{-rs} \,d\nu_s\Big] \leq V(x).
    \end{equation*}
    Letting first $n \to \infty$ and then $T \to \infty$, monotone convergence yields $J_r(x;\nu) \leq V(x)$. Taking the supremum then completes the proof.
\end{proof}

\subsection{Necessary and sufficient conditions}

\begin{theorem} \label{thm:D}
    Suppose that Assumptions~\ref{Ass:X} and \ref{Ass:boundary} hold, let $r>0$ and $y^*\in\I$. Then the following are equivalent.
    \begin{enumerate}[\rm (a)]
        \item the barrier policy $\nu^{(y^*)}$ is optimal for (D) for all $x \in \I$;
        \item the following conditions hold:
        \begin{enumerate}
            \item[\rm (D1)] $\psi_r'(y^*)=\min_{x\in\I}\psi_r'(x)$;
            \item[\rm (D2)] $\theta_r(x)\le\theta_r(y^*)$ for all $x\in[y^*,\fr)$;
        \end{enumerate}
        \item $\psi_r''(y^*)=0$, $\psi_r'(x)\ge\psi_r'(y^*)$ for all $x\in(\fl,y^*]$, and (D2) holds.
    \end{enumerate}
    In this case, $V_r = V^{(y^*)}$, where $V^{(y^*)}$ is given by \eqref{Eq:barrier-value}, and $V_r \in C^2(\I)$.
\end{theorem}

\begin{proof}
    We prove the result in the following four steps.
    
    \smallskip
    {\it Step 1: (a) implies (D1).}
    By (a) and Lemma~\ref{lem:barrier-D}, $V_r(x)=\psi_r(x)/\psi_r'(y^*)$ for $x \leq y^*$.
    Fix $y \in \I$ and choose $x \in (\fl, \min\{y, y^*\})$. Since $\nu^{(y)} \in \A$, Lemma~\ref{lem:barrier-D} gives
    \begin{equation*}
        \frac{\psi_r(x)}{\psi_r'(y)}=J_r(x;\nu^{(y)})\le V_r(x)=\frac{\psi_r(x)}{\psi_r'(y^*)},
    \end{equation*}
    and hence $\psi_r'(y) \geq \psi_r'(y^*)$. As $y \in \I$ was arbitrary, (D1) holds.
    
    \smallskip
    {\it Step 2: (a) implies (D2).}
    By Step 1, $y^*$ is an interior minimum of $\psi_r'$, so we must have $\psi_r''(y^*)=0$. Hence, using the equation $\frac{\sigma^2}2 \psi_r'' = r \psi_r - b \psi_r'$, we have $b(y^*) \, \psi_r'(y^*) = r \, \psi_r(y^*)$, which by definition of $\theta_r$ is the same as
    \begin{equation} \label{Eq:smoothfit}
        \theta_r(y^*) = r \Big(\frac{\psi_r(y^*)}{\psi_r'(y^*)} - (y^*-\fl)\Big).
    \end{equation}
    Consequently, the function $V^{(y^*)} = V_r$ satisfies
    \begin{equation} \label{Eq:GV-above}
        (\mathcal{G}-r)V^{(y^*)}(x) = b(x) - r\Big(x-y^*+\frac{\psi_r(y^*)}{\psi_r'(y^*)}\Big) = \theta_r(x)-\theta_r(y^*), \quad x > y^*.
    \end{equation}
    Assume, aiming for a contradiction, that $\theta_r(x_0) > \theta_r(y^*)$ for some $x_0 > y^*$. By continuity, there exists $\eps > 0$ such that $[x_0 - \eps, x_0 + \eps] \subset (y^*, \fr)$ and $\theta_r(x) > \theta_r(y^*)$ for all $x \in [x_0-\eps, x_0+\eps]$.
    Let $\tau_\eps:= \inf\{t \geq 0 \,:\, X_t \notin (x_0-\eps, x_0+\eps)\}$ and consider the policy $\hat{\nu}$ that does nothing before $\tau_\eps$ and then follows the barrier policy $\nu^{(y^*)}$ from the state $X_{\tau_\eps}$. Then $\hat\nu\in\A$. Since $V^{(y^*)}(x)=x-y^*+\psi_r(y^*)/\psi_r'(y^*)$ on $[x_0-\eps,x_0+\eps]\subset(y^*,\fr)$, It\^o's formula applied to $e^{-rt}V^{(y^*)}(X_t)$ on $[0,\tau_\eps]$ gives
    \begin{equation*}
        \E_{x_0}\big[e^{-r\tau_\eps}V^{(y^*)}(X_{\tau_\eps})\big]=V^{(y^*)}(x_0)+\E_{x_0}\Big[\int_0^{\tau_\eps}e^{-rs}\,(\mathcal{G}-r)V^{(y^*)}(X_s)\,ds\Big],
    \end{equation*}
    where we also used that the stochastic integral has zero mean, since $\sigma V'=\sigma$ is bounded on $[x_0-\eps,x_0+\eps]$ and $\E_{x_0}[\tau_\eps]<\infty$. Furthermore, the strong Markov property and Lemma~\ref{lem:barrier-D} give
    \begin{equation*}
        J_r(x_0;\hat\nu)=\E_{x_0}\big[e^{-r\tau_\eps}J_r(X_{\tau_\eps};\nu^{(y^*)})\big]=\E_{x_0}\big[e^{-r\tau_\eps}V^{(y^*)}(X_{\tau_\eps})\big].
    \end{equation*}
    Combining the two identities with \eqref{Eq:GV-above}, and using that $\theta_r(x)-\theta_r(y^*)>0$ for $x \in [x_0-\eps,x_0+\eps]$ and $\tau_\eps>0$ $\P_{x_0}$-a.s., we obtain
    \begin{equation*}
        J_r(x_0;\hat\nu)=V^{(y^*)}(x_0)+\E_{x_0}\Big[\int_0^{\tau_\eps}e^{-rs}\big(\theta_r(X_s)-\theta_r(y^*)\big)\,ds\Big]>V^{(y^*)}(x_0)=V_r(x_0).
    \end{equation*}
    This contradicts the definition of $V_r$, and hence (D2) holds.
    
    \smallskip
    {\it Step 3: (b) implies (c).}
    Since $y^*$ is an interior minimum of $\psi_r'$, it must be a critical point of $\psi_r'$ and thus satisfies $\psi_r''(y^*) = 0$.
    
    \smallskip
    {\it Step 4: (c) implies (a).}
    Denote $V := V^{(y^*)}$. Lemma~\ref{lem:barrier-D} implies that $V = J_r(\cdot;\nu^{(y^*)}) \leq V_r$. Thus to show that $V = V_r$ it remains to establish the conditions of Lemma~\ref{lem:verification-D}. By (c) we have $V(y^* \pm) = \psi_r(y^*)/\psi_r'(y^*)$, $V'(y^*\pm)=1$ and $V''(y^*-)= \psi_r''(y^*)/\psi_r'(y^*) = 0 = V''(y^*+)$. Thus $V \in C^2(\I)$. Moreover, $V \geq 0$, $V'= \psi_r'/\psi_r'(y^*) \geq 1$ on $(\fl, y^*]$ and $V'= 1$ on $(y^*, \fr)$. Finally, $(\mathcal{G}-r)V = 0$ on $(\fl, y^*)$, and by $\psi_r''(y^*) = 0$ the equation \eqref{Eq:GV-above} holds, which using (D2) and continuity yields $(\mathcal{G}-r)V \leq 0$ on $[y^*,\fr)$. This completes the proof.
\end{proof}

Condition (D2) has the following interpretation. When $\psi_r''(y^*) = 0$ holds, we get by \eqref{Eq:smoothfit} that (D2) is equivalent to
\begin{equation} \label{Eq:D2-interpretation}
    b(x)\le r V^{(y^*)}(x), \quad \text{or equivalently} \quad \frac{b(x)-b(y^*)}{x-y^*}\le r, \quad x \in (y^*, \fr).
\end{equation}
Keeping $X$ above $y^*$ for a short time $dt$ yields the growth $b(x) \, dt$, but postponing the barrier policy for that time costs $rV^{(y^*)}(x)\,dt$. Thus (D2) states that it is never optimal to hold the state above the barrier. The second condition in \eqref{Eq:D2-interpretation} says that this happens exactly when the average marginal productivity of the state above $y^*$ does not exceed the discount rate. Condition (D2) cannot be dropped by Example~\ref{ex:counter}, but it is also not needed if the starting state $x$ is below $y^*$. Indeed, by (D1) the function $x \mapsto \psi_r(x) / \psi_r'(y^*)$ satisfies the conditions of Lemma~\ref{lem:verification-D} on $\I$, and hence $V_r(x) \leq V^{(y^*)}(x)$ for all $x \leq y^*$.

The case $y^* = \fl$ corresponds to immediate liquidation, which is characterised as follows.
\begin{proposition} \label{prop:liquidation}
    Suppose that Assumptions~\ref{Ass:X} and \ref{Ass:boundary} hold and let $r>0$. Then the liquidation policy $\nu^{(\fl)}$ is optimal for all $x \in \I$, i.e.~$V_r(x) = x - \fl$ for all $x \in \I$, if and only if $\theta_r(x) \leq 0$ for all $x \in \I$.
\end{proposition}

\begin{proof}
    If $\theta_r \leq 0$ on $\I$, then $V = \mathrm{id} - \fl$ satisfies $V \geq 0$, $V'=1$ and $(\mathcal{G}-r)V = \theta_r \leq 0$. Hence  $V \geq V_r$ by Lemma~\ref{lem:verification-D} and  $V = J_r(\cdot; \nu^{(\fl)}) \leq V_r$ by Lemma~\ref{lem:barrier-D}.
    
    Conversely, suppose that $\theta_r(x_0) > 0$ for some $x_0 \in \I$. Then the policy which does nothing until the exit time $\tau_\eps$ of $X$ from a small interval around $x_0$ where $\theta_r > 0$, and liquidates immediately after, yields analogously to Step 2 of the proof of Theorem~\ref{thm:D}
    \begin{equation*}
        \E_{x_0}\big[e^{-r\tau_\eps}(X_{\tau_\eps} - \fl)\big]= x_0-\fl +\E_{x_0}\Big[\int_0^{\tau_\eps}e^{-rs}\theta_r(X_s)\,ds\Big]>x_0-\fl.
    \end{equation*}
    Thus, liquidation is not optimal at $x_0$.
\end{proof}

Theorem~\ref{thm:D} and Proposition~\ref{prop:liquidation} describe exactly when the optimal policy is of barrier type. The remaining cases are of two different types. If (D1) holds for some $y^*$ but (D2) fails for every such $y^*$, then no barrier policy is optimal for all initial states (Example~\ref{ex:counter}).
If (D1) fails, and thus $\psi_r'$ does not attain its infimum on $\I$, then no barrier policy is optimal for all initial states. When this infimum is approached as $y \uparrow \fr$, for example when $\psi_r'$ is decreasing on $\I$, the supremum of the values $J_r(x;\nu^{(y)})$ is $\psi_r(x)/\inf_\I \psi_r'$ and it is not attained (similar to \cite{ShreveLehoczkyGaver1984}). This infimum can also be approached as $y \downarrow \fl$, for example when $\psi_r'$ is increasing on $\I$. Then $\frac{d}{dy}V^{(y)}(x) \leq 0$ for all $x$ by \eqref{Eq:barrier-value}. In this case the barrier values increase as $y \downarrow \fl $, and an optimal policy might not exist (Example~\ref{ex:CIR}). Finally, if $\psi_r'(\fl+) = 0$, then this infimum $0$ is not attained, and no barrier policy is optimal for every $x \in \I$: the optimal policy can for example liquidate at small values of the state and reflect at large values of the state (Example~\ref{ex:Allee}) .

\subsection{Sufficient conditions}

Theorem~\ref{thm:D} includes the classical sufficient conditions, where the net appreciation rate is assumed to be single-peaked or where $b' \leq r$, see e.g. \cite{ShreveLehoczkyGaver1984, Alvarez2000, Alvarez2001}. The corollary below contains one version of these conditions that requires only studying the shape and boundary behaviour of $\theta_r$.

\begin{corollary}[Single-peaked net appreciation rate] \label{cor:D-single-peaked}
    Suppose that Assumptions~\ref{Ass:X} and \ref{Ass:boundary} hold, $b \in C^1(\I)$ and $r > 0$. Assume that:
    \begin{enumerate}[\rm (i)]
        \item there is $\hat{x}_r \in [\fl,\fr)$ such that $\theta_r$ is strictly increasing on $(\fl,\hat{x}_r]$ and strictly decreasing on $[\hat{x}_r,\fr)$;
        \item $\theta_r(\fl+) \geq 0$ and $\lim_{x \uparrow \fr} \theta_r(x) < 0$;
        \item if $\hat{x}_r = \fl$, then $0 < \theta_r(\fl+) < \infty$ and $\fl$ is exit or regular.
    \end{enumerate}
    Then $\theta_r$ has a unique zero $\bar{x}_r \in \I$, and the equation $b(y) = rV^{(y)}(y)$ has a unique solution $y^*_r \in \I$, which satisfies $\hat{x}_r < y^*_r < \bar{x}_r$. Moreover, (D1)--(D2) hold with $y^* = y^*_r$, and so the barrier policy $\nu^{(y^*_r)}$ is optimal for (D) for all $x \in \I$.
\end{corollary}

\begin{proof}
    By (i)--(iii), there is a unique $\bar{x}_r \in (\hat{x}_r, \fr)$ such that $\theta_r > 0$ on $(\fl,\bar{x}_r)$ and $\theta_r < 0$ on $(\bar{x}_r, \fr)$. In particular, $b = \theta_r + r (x- \fl) > 0$ on $(\fl, \bar{x}_r)$, which implies using $(1/S')'=bm'$ that $1/S'$ is increasing on $(\fl, \bar{x}_r)$.
    
    We first show that $\psi_r/S' \to 0$ as $x \downarrow \fl$. Since $1/S'$ is positive and increasing on $(\fl,\bar{x}_r)$, the limit $L := \lim_{x \downarrow \fl} 1/S'(x) \in [0,\infty)$ exists. On one hand, if $S(\fl+) = -\infty$, then $L = 0$, since $L > 0$ would make $S'$ bounded near $\fl$. Moreover, as $\psi_r$ is positive and increasing, it is bounded near $\fl$, and hence $\psi_r/S' \to 0$. On the other hand, if $S(\fl+) > -\infty$, then $\fl$ is natural, exit or regular \cite[p.~234]{KarlinTaylor1981}, and thus $\psi_r(\fl+) = 0$ by \eqref{Eq:psi-boundary}. Hence $\psi_r/S' \to 0$ in this case as well.
    
    Since $\theta_r(\fl+) < \infty$ by (i) and (iii), \eqref{Eq:Q} and \eqref{Eq:psi-boundary} now imply that $Q_r(\fl+) = -\theta_r(\fl+) \psi_r^+(\fl) \leq 0$, where the inequality is strict if $\hat{x}_r = \fl$. By integrating \eqref{Eq:Qprime} and using $\psi_r' / S' > 0$, we find that $Q_r$ is strictly decreasing on $(\fl, \hat{x}_r]$ and strictly increasing on $[\hat{x}_r,\fr)$. Hence $Q_r < 0$ on $(\fl, \hat{x}_r]$, or sufficiently close to $\fl$ if $\hat{x}_r = \fl$. A direct computation then shows that $h := (\psi_r - (\mathrm{id} - \fl) \psi_r')/S'$ satisfies $h' = \psi_r \theta_r m'$ and $Q_r = rh - \theta_r \psi_r'/S'$. Furthermore, $h(\fl+) = 0$, since $\psi_r/S' \to 0$ and $\psi_r'/S'$ is bounded near $\fl$ by \eqref{Eq:psiprime}. Hence $h(\bar{x}_r) > 0$, and $Q_r(\bar{x}_r) = rh(\bar{x}_r)>0$.
    Consequently, $Q_r$ has a unique zero $y^*_r \in (\hat{x}_r,\bar{x}_r)$, so that $Q_r < 0$ on $(\fl,y^*_r)$ and $Q_r > 0$ on $(y^*_r, \fr)$. Thus $\psi_r'$ is strictly decreasing on $(\fl, y^*_r]$ and strictly increasing on $[y^*_r, \fr)$, which gives (D1). Condition (D2) holds since $\theta_r$ is decreasing on $[y^*_r, \fr)$. The claim then follows by Theorem~\ref{thm:D}.
\end{proof}


\section{The ergodic problem}
\label{sec:E}

In the ergodic problem, a barrier policy has a positive yield only if the reflected process behaves sufficiently well in the long run. We therefore impose the following condition.

\begin{assumption} \label{Ass:E0}
    The lower boundary is non-attracting, namely $S(\fl+)=-\infty$, and $M(y) = m((\fl,y))<\infty$ for all $y\in\I$.
\end{assumption}

Under Assumption~\ref{Ass:E0}, $\fl$ is either natural or entrance \cite[p.~234]{KarlinTaylor1981}, and by \eqref{Eq:entrance} it is entrance if and only if $\int_{\fl}^{c_0} M(z)S'(z)\,dz < \infty$. When $\fl$ is natural, we will also need the following mild condition on the drift.

\begin{assumption} \label{Ass:E2}
    The limit $b(\fl+):=\lim_{x\downarrow\fl}b(x)$ exists in $[-\infty,\infty]$.
\end{assumption}

\begin{remark} \label{rem:E-ass}
    (a) If $S(\fl+)>-\infty$, then the expected cumulative yield of every barrier policy is finite, and its long-run yield vanishes. Indeed, applying It\^o's formula to $(S(X^{(y)}_t)-S(\fl+))/S'(y)$, we obtain $\E_x[\nu^{(y)}_T] \leq (S(x\wedge y) - S(\fl+))/S'(y)+(x-y)^+$ for all $T \geq 0$. If $S(\fl+) = -\infty$ but $M=\infty$, the reflected process is not positive recurrent.
    
    (b) Under Assumptions~\ref{Ass:E0} and \ref{Ass:E2}, the value $b(\fl+)$ is restricted by the boundary behaviour. Indeed, $b$ is bounded from above near $\fl$ unless $b(\fl+)=+\infty$, so that Lemma~\ref{lem:kappa-average} below applies and shows that $\kappa(y)\to b(\fl+)$ as $y\downarrow \fl$. Since $\kappa>0$, this gives $b(\fl+)\in[0,\infty]$. If $b(\fl+)>0$, then $\kappa$ is bounded away from zero near $\fl$, so that $\int_\fl^{c_0}S'M\,dz=\int_\fl^{c_0}\kappa(z)^{-1}\,dz<\infty$ and $\fl$ is entrance by \eqref{Eq:entrance}. Consequently,
    \begin{equation*}
        b(\fl+)=0\quad\text{whenever $\fl$ is natural}, \quad \text{and} \quad b(\fl+)=\lim_{y\downarrow\fl} \kappa(y) \leq \sup_\I \kappa \quad \text{in general}.
    \end{equation*}
    Assumption~\ref{Ass:E2} is essentially used to exclude oscillating drifts that do not converge as $x\downarrow\fl$.
\end{remark}

\begin{lemma} \label{lem:kappa-average}
    Suppose that Assumptions~\ref{Ass:X}, \ref{Ass:boundary} and \ref{Ass:E0} hold, and either that $b$ is bounded from above near $\fl$, or that $b(\fl+) = +\infty$. Then $\int_{\fl}^{y}|b(z)|\, m(dz) < \infty$ for all $y \in \I$, $\lim_{x \downarrow \fl} 1/S'(x) = 0$, and
    \begin{equation} \label{Eq:kappa-average}
        \kappa(y) = \frac{1}{M(y)} \int_{\fl}^{y} b(z) \, m(dz), \quad y \in \I.
    \end{equation}
\end{lemma}
\begin{proof}
    Fix $c \in \I$. By \eqref{Eq:Sm}, $\frac{d}{dx}\frac{1}{S'(x)} = b(x)m'(x)$, and hence for $x < c$ we have $\frac{1}{S'(x)} = \frac{1}{S'(c)} - \int_x^c b^+(z) \,m(dz)+\int_x^c b^-(z)\,m(dz)$, where $b^+$ denotes the positive part and $b^-$ the negative part of $b$.
    If $b$ is bounded from above near $\fl$, the first integral converges as $x \downarrow \fl$ since $M(c) < \infty$ by Assumption~\ref{Ass:E0}. If the second integral diverges, then $1/S'(x) \to \infty$, and so $S'$ would be bounded near $\fl$. This would imply $S(\fl+)>-\infty$, which contradicts Assumption~\ref{Ass:E0}. Thus both integrals converge and $L:= \lim_{x \downarrow \fl} 1/S'(x) \in [0, \infty)$ exists.
    If $b \to +\infty$, then $b > 0$ near $\fl$ and $1/S'$ is monotone near $\fl$. Thus $L \in [0,\infty)$ exists in this case as well, and $\int_\fl^c b \,dm = 1/S'(c) - L < \infty$.
    In both cases, $L > 0$ would imply that $S'$ is bounded near $\fl$, and hence we would have $S(\fl+) > -\infty$, which again contradicts Assumption~\ref{Ass:E0}. Thus $L = 0$ and $1/S'(y)=\int_{\fl}^y b \,dm$, completing the proof.
\end{proof}

\subsection{Barrier policies and verification}

The following result identifies $\kappa(y)$ as the ergodic yield of the barrier policy at $y$.

\begin{proposition} \label{prop:yield}
    Suppose that Assumptions~\ref{Ass:X}, \ref{Ass:boundary} and \ref{Ass:E0} hold. Then, for every $y\in\I$ and every $x\in\I$,
    \begin{equation*}
        \lim_{T\to\infty}\frac{1}{T}\,\E_x\big[\nu^{(y)}_T\big]=\kappa(y)=\frac{1}{S'(y)M(y)}.
    \end{equation*}
\end{proposition}
\begin{proof}
    Since the initial jump $(x-y)^+$ does not affect the ergodic yield, it suffices to consider $x \leq y$. Note that $\tau^{\nu^{(y)}} = \infty$ a.s., since $\fl$ is unattainable.
    Let $\tau_n := \inf \{t \geq 0 \, :\, X^{(y)}_t \leq \fl+ \frac{1}{n} \}$, so that $\tau_n \uparrow \infty$ a.s.
    
    \smallskip
    {\it Step 1: Lower bound.}
    Let $f'(z) := \kappa(y) S'(z) M(z)$ for $z \in (\fl, y]$. Then 
    $$
        (\mathcal{G} f)(z) = \kappa(y)\frac{1}{m'} \frac{d}{dz} M(z) = \kappa(y),
    $$ 
    $f'(y) = 1$, and $f(z) \leq f(y)$ for all $z \in (\fl, y]$. Writing $\nu := \nu^{(y)}$, It\^o's formula then gives
    \begin{align*}
        f(X^{(y)}_{T \wedge \tau_n}) & = f(x) + \int_0^{T \wedge \tau_n} \mathcal{G} f(X^{(y)}_s)\,ds + \int_0^{T \wedge \tau_n} \sigma(X^{(y)}_s) f'(X^{(y)}_s)\,dW_s - \int_0^{T \wedge \tau_n} f'(X^{(y)}_s) \,d\nu_s\\
        & = f(x) + \kappa(y)\,(T\wedge\tau_n)+\int_0^{T\wedge\tau_n}\sigma(X^{(y)}_s) f'(X^{(y)}_s)\,dW_s - \nu_{T \wedge \tau_n},
    \end{align*}
    where we used $\mathcal{G} f = \kappa(y)$ and that $\nu$ increases only when $X^{(y)}=y$, which gives $\int_0^{t}f'(X^{(y)}_s)\,d \nu_s = f'(y) \, \nu_t = \nu_t$. Taking $n$ large enough to have $x > \fl + \frac{1}{n}$, the process $X^{(y)}$ takes values in $[\fl + \frac{1}{n}, y]$ on $[0, \tau_n]$. Then $\sigma f'$ is bounded, and so the stochastic integral has zero mean. Taking expectations and using $f(X^{(y)}_{T\wedge\tau_n}) \leq f(y)$, we obtain
    \begin{equation*}
        \E_x\big[\nu_{T \wedge \tau_n}\big] = f(x) - \E_x\big[f(X^{(y)}_{T \wedge \tau_n})\big]+ \kappa(y) \,\E_x[T \wedge \tau_n] \geq f(x) - f(y) + \kappa(y)\, \E_x[T \wedge \tau_n].
    \end{equation*}
    Letting $n \to \infty$, we get by the monotone convergence theorem that $\E_x[\nu^{(y)}_T] \geq f(x)-f(y)+\kappa(y)T$, and thus $\liminf_{T\to\infty}\frac{1}{T}\E_x[\nu^{(y)}_T] \geq \kappa(y)$.
    
    \smallskip
    {\it Step 2: Upper bound.}
    Fix $\eps > 0$. Since $M$ is continuous and strictly increasing with $M(\fl+) = 0$, there exists a unique $a_\eps \in(\fl, y)$ such that $(\kappa(y)+\eps) M(a_\eps) = \eps M(y)$. Define $h$ on $(\fl,y]$ by $h(\fl+) = 0$ and
    \begin{equation*}
        h'(z):=
        \begin{cases}
            0, & z \in (\fl, a_\eps],\\
            S'(z) \big((\kappa(y) + \eps)M(z) - \eps M(y)\big), & z \in (a_\eps, y].
        \end{cases}
    \end{equation*}
    Then $h \in C^1((\fl,y])$, $h' \geq 0$, $h'(y) = S'(y)\kappa(y)M(y) = 1$, $h$ is bounded on $(\fl,y]$, and $\mathcal{G} h = 0$ on $(\fl, a_\eps)$ and $\mathcal{G} h = \kappa(y)+\eps$ on $(a_\eps, y)$. Then applying It\^o's formula, taking expectations, and applying the properties of $h$ gives
    \begin{equation*}
        \E_x\big[\nu^{(y)}_{T\wedge\tau_n}\big] = h(x) - \E_x \big[h(X^{(y)}_{T\wedge\tau_n})\big] +  \E_x\Big[\int_0^{T\wedge\tau_n}\mathcal{G} h(X^{(y)}_s) \, ds\Big] \leq h(x) + (\kappa(y) + \eps) \, T.
    \end{equation*}
    Letting $n\to\infty$, dividing by $T$, and then letting $T \to \infty$ gives $\limsup_{T \to \infty} \frac{1}{T}\E_x[\nu^{(y)}_T]\le\kappa(y)+\eps$. Since $\eps > 0$ was arbitrary, the claim follows from Steps 1 and 2.
\end{proof}

\begin{lemma}[Verification for (E)] \label{lem:verification-E}
    Let $\lambda \geq 0$, and let $v \in C^1(\I)$ be such that $v'$ is locally absolutely continuous with a locally bounded derivative, $v' \geq 1$ on $\I$, $v(\fl+) > -\infty$, and $\mathcal{G} v \leq \lambda$ a.e.~on $\I$. Then, for all $\nu \in \A$, $x \in \I$ and $T \geq 0$,
    \begin{equation*}
        \E_x[\nu_T]\le v(x)-v(\fl+)+\lambda T.
    \end{equation*}
    In particular, $\beta \leq \lambda$ on $\I$.
\end{lemma}
\begin{proof}
    Fix $\nu \in \A$ and $x \in \I$, and let $\tau_n$ be as in the proof of Lemma~\ref{lem:verification-D}. Repeating the same argument, applied to $v(X^{\nu})$ with $r=0$, gives
    \begin{equation*}
        \E_x\big[\nu_{T\wedge \tau_n}\big] \leq v(x) -\E_x \big[v(X^{\nu}_{T\wedge \tau_n})\big] + \lambda T \leq v(x) -v(\fl+) + \lambda T.
    \end{equation*}
    Letting $n \to \infty$, monotone convergence yields the claim.
\end{proof}

\subsection{Necessary and sufficient conditions}

\begin{theorem} \label{thm:E}
    Suppose that Assumptions~\ref{Ass:X}, \ref{Ass:boundary} and \ref{Ass:E0} hold, and that either $\fl$ is entrance or Assumption~\ref{Ass:E2} holds. Then for $y_0 \in \I$ the following are equivalent:
    \begin{enumerate}[\rm (a)]
        \item the barrier policy $\nu^{(y_0)}$ is optimal for (E) for all $x \in \I$;
        \item {\rm (E1)} $\kappa(y_0) = \max_{y \in \I} \kappa(y)$.
    \end{enumerate}
    In this case, $\beta(x) = \kappa(y_0)$ for all $x \in \I$. 
\end{theorem}
\begin{proof}
    {\it Step 1: (a) implies (b).} Every barrier policy $\nu^{(y)}$ is admissible, and Proposition~\ref{prop:yield} gives $J_E(x; \nu^{(y)}) = \kappa(y)$. Hence (a) implies $\kappa(y_0) = \beta(x) \geq \kappa(y)$ for all $y \in \I$.
    
    \smallskip
    {\it Step 2: (b) implies (a) when $\fl$ is entrance.}
    Let $\lambda^*:=\kappa(y_0)$ and define
    \begin{equation*}
        v(x):= \lambda^*\int_{c_0}^x S'(z)M(z) \,dz, \quad x \in \I.
    \end{equation*}
    Since $\fl$ is entrance, \eqref{Eq:entrance} implies that $v$ is bounded from below. Moreover, $v' = \lambda^*S'M = \lambda^*/\kappa\ge1$ by (E1), and $\mathcal{G} v = \frac{\lambda^*}{m'}\frac{dM}{dx} = \lambda^*$ on $\I$. Lemma~\ref{lem:verification-E} thus gives $\beta \leq \lambda^*$, while Proposition~\ref{prop:yield} implies that the barrier policy has $J_E(x; \nu^{(y_0)}) = \lambda^*$ for all $x \in \I$. Hence, $\nu^{(y_0)}$ is optimal and $\beta = \lambda^*$.
    
    \smallskip
    {\it Step 3: (b) implies (a) when $\fl$ is natural.}
    In this case, the function $v$ from Step 2 is unbounded from below by \eqref{Eq:entrance}. Thus we argue following \cite{LiangLiuZervos2025} and change $v$ near the lower boundary. 
    
    Let $\lambda^* := \kappa(y_0)$ and fix $\lambda > \lambda^*$. By Assumption~\ref{Ass:E2} and Remark~\ref{rem:E-ass}(b), $b(\fl+)= 0 <\lambda$, and so there exists $a' \in \I$ such that $b < \lambda$ on $(\fl, a']$. In particular, $b$ is bounded from above near $\fl$, and Lemma~\ref{lem:kappa-average} applies. Define
    \begin{equation*}
        H(x) := \lambda M(x) - \frac{1}{S'(x)} = \int_{\fl}^{x} \big(\lambda-b(z)\big)\,m(dz) = \big(\lambda-\kappa(x)\big) M(x), \quad x \in \I.
    \end{equation*}
    Then $H(x) \geq (\lambda - \lambda^*) M(x) > 0$ on $\I$ by (E1), $H(\fl+) = 0$, and $H$ is strictly increasing on $(\fl, a']$. Choose $a \in (\fl, a']$ such that $H(a) \leq (\lambda - \lambda^*) M(a')$. Then $H(x) \geq H(a)$ for all $x \geq a$: on $[a, a']$ as $H$ is increasing, and on $[a',\fr)$ as $H(x) \geq (\lambda-\lambda^*)M(x) \geq (\lambda-\lambda^*) M(a')$. Define $v$ by $v(c_0) = 0$ and
    \begin{equation*}
        v'(x):=
        \begin{cases}
            1, & x \in (\fl, a],\\
            S'(x) \big(\lambda M(x) - H(a)\big), & x \in (a, \fr).
        \end{cases}
    \end{equation*}
    Since $\lambda M(a) -  H(a) = 1/S'(a)$, $v'$ is continuous, and $v'$ is locally absolutely continuous with a locally bounded derivative. For $x > a$ we have $v'(x) - 1 = S'(x) \big(H(x)-H(a)\big) \geq 0$, and hence $v' \geq 1$ on $\I$. On $(a, \fr)$ we have $\frac{d}{dx}\frac{v'}{S'} = \lambda m'$, and so $\mathcal{G} v = \lambda$ on $(a, \fr)$. Moreover, $\mathcal{G} v =  b \leq \lambda$ on $(\fl, a)$. Finally, $v$ is increasing and $v(x) \geq v(a) - (a-\fl)$ for $x \leq a$, which shows that $v$ is bounded from below. Consequently, $v$ satisfies all the conditions of Lemma~\ref{lem:verification-E}, which implies that $\beta \leq \lambda$. Since $\lambda > \lambda^*$ was arbitrary, we have $\beta \leq \lambda^*$. Thus the claim follows by Proposition~\ref{prop:yield} as in Step 2.
\end{proof}

In contrast to Theorem~\ref{thm:D}, no condition above the barrier is needed. The reason is that the ergodic criterion does not depend on what happens before the controlled process enters $(\fl, y_0]$. 

If $\kappa$ does not attain its supremum on $\I$, barrier policies cannot be optimal. If $\sup_\I \kappa < \infty$ and $\fl$ is entrance or Assumption~\ref{Ass:E2} holds, the argument of Steps 2--3 using $\lambda^* := \sup_\I \kappa$ shows that $\beta \leq \sup_\I \kappa$. Thus $\beta = \sup_\I \kappa$ is approached by barrier policies. This supremum is approached at $\fl$ or at $\fr$. In the former case, $\fl$ is entrance, and under Assumption~\ref{Ass:E2} the supremum must be equal to $b(\fl+)$ by Remark~\ref{rem:E-ass}(b) (see Example~\ref{ex:CIR}).

\subsection{Sufficient conditions}

The following result is the ergodic counterpart of Corollary~\ref{cor:D-single-peaked}, see e.g. \cite{AlvarezHening2022, LiangLiuZervos2025, EkströmMataSaarinen2026} for similar conditions.

\begin{corollary}[Single-peaked drift] \label{cor:E-single-peaked}
    Suppose that Assumptions~\ref{Ass:X}, \ref{Ass:boundary} and \ref{Ass:E0} hold. Assume that there is $\hat{x} \in \I$ such that $b$ is strictly increasing on $(\fl, \hat{x}]$ and strictly decreasing on $[\hat{x}, \fr)$, and that $\lim_{x \uparrow \fr} b(x) < 0$. Then $b$ has a unique zero $\bar{x} \in \I$, and the equation $b(y) = \kappa(y)$ has a unique solution $y_0 \in \I$, which satisfies $\hat{x} < y_0 < \bar{x}$. Moreover, (E1) holds, so that the barrier policy $\nu^{(y_0)}$ is optimal for (E) for all $x \in \I$, and $\beta = b(y_0)$.
\end{corollary}

\begin{proof}
    Since $b$ is increasing near $\fl$, Assumption~\ref{Ass:E2} holds and $b(\fl+) \geq 0$ by Remark~\ref{rem:E-ass}(b). Thus there exists a unique $\bar{x} \in (\hat{x}, \fr)$ such that $b > 0$ on $(\fl, \bar{x})$ and $b < 0$ on $(\bar{x}, \fr)$. By Lemma~\ref{lem:kappa-average}, the function
    \begin{equation*}
        H(y) := M(y) \big( b(y) - \kappa(y) \big) = \int_\fl^y \big(b(y) - b(z)\big) \, m(dz), \quad y \in \I,
    \end{equation*}
    has the same sign as $b - \kappa$. Since $b$ is strictly increasing on $(\fl, \hat{x}]$, we have $H > 0$ on $(\fl,\hat{x}]$. Since $b$ is strictly decreasing on $[\hat{x}, \fr)$, we have for $\hat{x} \leq y < y' < \fr$ that
    \begin{equation*}
        H(y') - H(y) = \big(b(y')-b(y)\big) M(y) + \int_y^{y'} \big(b(y')-b(z)\big) \, m(dz) < 0.
    \end{equation*}
    Thus $H$ is strictly decreasing on $[\hat{x}, \fr)$, and $H(\bar{x}) = -\int_\fl^{\bar{x}}b \, dm < 0$. Hence $H$ has a unique zero $y_0 \in (\hat{x}, \bar{x})$, with $H > 0$ on $(\fl,y_0)$ and $H < 0$ on $(y_0, \fr)$. By \eqref{Eq:kappaprime}, $\kappa$ is strictly increasing on $(\fl, y_0]$ and strictly decreasing on $[y_0, \fr)$, which gives (E1). Theorem~\ref{thm:E} then completes the proof.
\end{proof}


\section{The Abelian limit}
\label{sec:Abelian}

In this section we connect the discounted and the ergodic problems as $r \downarrow 0$. We first proceed heuristically and fix a policy $\nu$. Then changing the order of integration gives
\begin{equation*}
    \int_{[0, \tau^\nu]} e^{-rs} \, d\nu_s = \int_{[0, \infty)} \Big( \int_s^\infty r e^{-rt} \, dt \Big) \, d\nu_s = r \int_0^\infty e^{-rt} \, \nu_t \, dt .
\end{equation*}
Hence taking expectations and changing the order of integration again yields
\begin{equation} \label{Eq:Abel-mean}
    rJ_r(x; \nu) = r^2 \int_0^\infty e^{-rt}\, \E_x[\nu_t]\,dt = \int_0^\infty \frac{\E_x[\nu_t]}{t} r^2 t e^{-rt} \, dt.
\end{equation}
The weight $r^2 t e^{-rt}$ is the density of $\Gamma(2, r)$ on $(0,\infty)$, for which the mass concentrates around times of order $1/r$ and escapes to infinity as $r \downarrow 0$. Thus $rJ_r(x;\nu)$ is a weighted average of the mean control rates $\E_x[\nu_t]/t$ over a horizon that is of order $1/r$. In particular, if the mean $\E_x[\nu_t]/t$ converges, then the value $rJ_r(x;\nu)$ should converge to the same limit. 

To make the arguments precise, we fix a reference point $c \in \I$ and normalise the increasing fundamental solutions by $\psi_r(c)=1$ for all $r>0$. Note that the values $V^{(y)}$ in \eqref{Eq:barrier-value} do not depend on this normalisation.

\begin{lemma} \label{lem:psi-limit}
    Suppose that Assumptions~\ref{Ass:X}, \ref{Ass:boundary} and \ref{Ass:E0} hold. Then, as $r \downarrow 0$,
    \begin{equation*}
        \psi_r \to 1 \quad \text{ and } \quad \frac{\psi_r'(y)}{r} \to S'(y)M(y) = \frac{1}{\kappa(y)} ,
    \end{equation*}
    uniformly on compact subsets of $\I$. Moreover, $r \mapsto \psi_r(x)$ is nonincreasing for $x \leq c$ and nondecreasing for $x \geq c$.
\end{lemma}

\begin{proof}
    Under Assumption~\ref{Ass:E0}, $\fl$ is natural or entrance, so that $\psi_r^+(\fl) = 0$ by \eqref{Eq:psi-boundary}. Moreover, for $\fl < z < x < \fr$, the identity $\P_z(\tau_x < \tau_a) = \frac{S(z)-S(a)}{S(x)-S(a)}$ for $a \in (\fl, z)$ and $S(\fl+) = -\infty$ imply that $\P_z(\tau_x < \infty)=1$.
    
    \smallskip
    {\it Step 1: Convergence of $\psi_r$.} 
    For $x \leq c$, \eqref{Eq:hitting} gives $\psi_r(x) = \E_x[e^{-r\tau_c}]$, which is nonincreasing in $r$ and converges by monotone convergence to $\P_x(\tau_c < \infty) = 1$ as $r \downarrow 0$. For $x \geq c$, \eqref{Eq:hitting} gives $\psi_r(x) = 1 / \E_c[e^{-r\tau_x}]$, which is nondecreasing in $r$ and converges to $1 / \P_c(\tau_x<\infty) = 1$. 
    Since $\psi_r$ is continuous and the convergence is monotone towards a continuous limit on both intervals $(\fl,c]$ and $[c,\fr)$, Dini's theorem implies uniform convergence on compact subsets of $\I$.
    
    \smallskip
    {\it Step 2: Convergence of $\frac{\psi_r'(y)}{r}$.} 
    By \eqref{Eq:psiprime} and $\psi_r^+(\fl) = 0$, we have $\frac{\psi_r'(y)}{r} = S'(y) \int_{\fl}^y \psi_r(z) \,m(dz)$. Let $[x_1, x_2] \subset \I$ and $r_0 > 0$. For $r \leq r_0$ and $z \in (\fl, x_2]$, Step 1 gives $0 < \psi_r(z) \leq \max\{1, \psi_{r_0}(x_2)\}$, while $M(x_2)<\infty$ by Assumption~\ref{Ass:E0}. Hence, by the dominated convergence theorem,
    \begin{equation*}
        \sup_{y \in[x_1, x_2]} \Big|\int_{\fl}^y \psi_r(z) \,m(dz) - M(y)\Big| \leq \int_{\fl}^{x_2} |\psi_r(z)-1| \,m(dz) \longrightarrow 0.
    \end{equation*}
    Since $S'$ is bounded on $[x_1, x_2]$, we have $\frac{\psi_r'(y)}{r} \to S'(y)M(y)$ uniformly on $[x_1, x_2]$.
\end{proof}

The next result shows that the values converge under the assumptions of the ergodic problem. Importantly, we do not need to assume that either problem is solved by a barrier policy.

\begin{theorem}[Convergence of the values] \label{thm:Abelian}
Suppose that Assumptions~\ref{Ass:X}, \ref{Ass:boundary} and \ref{Ass:E0} hold.
    \begin{enumerate}[\rm (i)]
        \item For every non-empty compact set $L \subset \I$,
        \begin{equation*}
            \liminf_{r \downarrow 0} \, \inf_{x \in L} r V_r(x) \geq \sup_{y \in \I} \kappa(y).
        \end{equation*}
        \item If additionally $\fl$ is entrance or Assumption~\ref{Ass:E2} holds, we have $\beta = \sup_\I \kappa$ and
        \begin{equation*}
            \lim_{r \downarrow 0} r V_r(x) = \beta(x) = \sup_{y \in \I} \kappa(y),
        \end{equation*}
        uniformly on compact subsets of $\I$.
    \end{enumerate}
\end{theorem}

\begin{proof}
    (i) Let $L \subset \I$ be compact and $y \in \I$. By Lemma~\ref{lem:barrier-D} $rJ_r(x; \nu^{(y)}) = \psi_r(x) \frac{r}{\psi_r'(y)}$ for $x \leq y$ and $rJ_r(x;\nu^{(y)}) = r(x-y) + \psi_r(y) \frac{r}{\psi_r'(y)} \geq \psi_r(y) \frac{r}{\psi_r'(y)}$ for $x > y$. Since $L \cup \{y\}$ is compact, we get by Lemma~\ref{lem:psi-limit} that
    \begin{equation*}
        \inf_{x \in L} r V_r(x) \geq \frac{\inf_{z \in L \cup \{y\}} \psi_r(z)}{\dfrac{\psi_r'(y)}{r}} \longrightarrow \frac{1}{S'(y)M(y)} = \kappa(y) \quad \text{as } r \downarrow 0.
    \end{equation*}
    Taking the supremum over $y \in \I$ yields the claim.
    
    (ii) If $\sup_\I \kappa = \infty$, then $\beta = \infty$ by Proposition~\ref{prop:yield}, and the claim follows from (i).
    Let $\lambda^* := \sup_\I \kappa < \infty$. Since every barrier policy is admissible, Proposition~\ref{prop:yield} gives $\beta(x) \geq \kappa(y)$ for all $x,y \in \I$, and hence $\beta \geq \lambda^*$. To obtain the reverse inequality, we fix $\lambda > \lambda^*$ and repeat the argument in Steps~2 and 3 of the proof of Theorem~\ref{thm:E}: Since $\kappa \leq \lambda^*$ on $\I$, the same constructions (with $\kappa(y_0)$ replaced by $\lambda^*$) provide a function $v \in C^1(\I)$ such that $v'$ is locally absolutely continuous with a locally bounded derivative, $\inf_\I v > -\infty$, $v' \geq 1$ and $\mathcal{G} v \leq \lambda$ a.e.~on $\I$. Lemma~\ref{lem:verification-E} then gives $\beta \leq \lambda$, and since $\lambda > \lambda^*$ was arbitrary, $\beta = \lambda^*$. Now let $r > 0$ and, for the fixed $\lambda$ and $v$ above, define
    \begin{equation*}
        w_r(x) := v(x) - \inf_\I v + \frac{\lambda}{r}, \quad x \in \I.
    \end{equation*}
    Then $w_r \geq 0$, $w_r' = v' \geq 1$ and
    \begin{equation*}
        (\mathcal{G}-r) w_r = \mathcal{G} v -\lambda-r\big(v-\inf_\I v\big) \leq 0 \quad\text{a.e. on } \I.
    \end{equation*}
    Lemma~\ref{lem:verification-D} thus gives $V_r \le w_r$, i.e.
    \begin{equation*}
        rV_r(x) \leq \lambda + r \big(v(x) - \inf_\I v\big), \quad x \in \I, \, r > 0.
    \end{equation*}
    Consequently, $\limsup_{r \downarrow 0} \sup_{x \in L} r V_r(x) \leq \lambda$ for every compact set $L \subset \I$. Since $\lambda > \lambda^*$ was arbitrary, (i) yields the claim.
\end{proof}

Naturally, for the convergence of the optimal barriers, we need slightly stronger assumptions.

\begin{theorem}[Convergence of the barriers] \label{thm:Abelian-barriers}
    Suppose that Assumptions~\ref{Ass:X}, \ref{Ass:boundary}, \ref{Ass:E0} and \ref{Ass:E2} hold, and that:
    \begin{enumerate}
    \item[(B1)] $\kappa$ has a unique global maximiser $y_0 \in \I$, and its maximum is not at the boundaries, i.e.
    \begin{equation*}
        \limsup_{y \downarrow \fl}\kappa(y) < \kappa(y_0) \quad \text{and} \quad \limsup_{y \uparrow \fr} \kappa(y) < \kappa(y_0);
    \end{equation*}
    \item[(B2)] there exists $r_0 > 0$ such that, for every $r \in (0, r_0)$, the barrier policy at some $y^*_r \in \I$ is optimal for (D) for all $x \in \I$.
    \end{enumerate}
    Then $y^*_r \to y_0$ as $r \downarrow 0$.
\end{theorem}
\begin{proof}
    By (B2) and Theorem~\ref{thm:D}, $y^*_r$ is a global minimiser of $\psi_r'$. Let $r_n \downarrow 0$ and write $y_n := y^*_{r_n}$. Every subsequence of $(y_n)$ has a further subsequence that converges in $[\fl, \fr]$ and it suffices to show that its limit is $y_0$. To simplify notation, we denote this further subsequence again by $(y_n)$ and its limit by $\bar{y} \in [\fl,\fr]$.
    
    \smallskip
    {\it Step 1: $\bar{y} \in \I$ implies $\bar{y} = y_0$.} If $\bar{y} \in \I$, there is a compact set $K \subset \I$ containing $y_0$, $\bar{y}$ and $y_n$ for all large $n$. Since $\frac{\psi_{r_n}'(y_n)}{r_n} \leq \frac{\psi_{r_n}'(y_0)}{r_n}$, the uniform convergence of $\frac{\psi_r'(y)}{r}$ on $K$ by Lemma~\ref{lem:psi-limit} gives $\frac{1}{\kappa(\bar{y})} \leq \frac{1}{\kappa(y_0)}$. Thus, $\kappa(\bar{y}) \geq \kappa(y_0)$, which gives $\bar{y} = y_0$ by (B1).
    
    \smallskip
    {\it Step 2: $\bar{y} \neq \fr$.} Let $\eps \in (0,1)$. Since $\psi_r \geq 1$ on $[c, \fr)$ and $\int_\fl^c \psi_r \,dm \to M(c)$ by Step~2 of the proof of Lemma~\ref{lem:psi-limit}, there exists $r_1 > 0$ such that, for all $y \geq c$ and $r \in (0,r_1)$,
    \begin{equation*}
        \frac{\psi_r'(y)}{r} = S'(y)\int_\fl^y\psi_r \,dm \geq S'(y)\big((1-\eps)M(c)+m((c,y))\big) \geq (1-\eps) S'(y)M(y).
    \end{equation*}
    If $\bar{y} = \fr$, then $(1-\eps) S'(y_n)M(y_n) \leq \frac{\psi_{r_n}'(y_n)}{r_n} \leq \frac{\psi_{r_n}'(y_0)}{r_n} \to S'(y_0)M(y_0)$. Hence $\limsup_n \kappa(y_n) \geq (1-\eps)\kappa(y_0)$. As $\eps$ is arbitrary, this contradicts the second condition in (B1).
    
    \smallskip
    {\it Step 3: $\bar{y} \neq \fl$.} Suppose that $\bar{y} = \fl$ and fix $x \in \I$. For sufficiently large $n$, we have $y_n < x$. Thus Lemma~\ref{lem:barrier-D} and \eqref{Eq:smoothfit} give
    \begin{equation*}
        r_nV_{r_n}(x) = r_n(x-y_n)+\frac{r_n\psi_{r_n}(y_n)}{\psi_{r_n}'(y_n)}=r_n(x-y_n)+b(y_n).
    \end{equation*}
    As $n \to \infty$, the left-hand side converges to $\kappa(y_0)$ by Theorem~\ref{thm:Abelian}(ii) and the right-hand side converges to $b(\fl+)$ by Assumption~\ref{Ass:E2}. Hence $b(\fl+)=\kappa(y_0)$. However, $b(\fl+) = \lim_{y \downarrow \fl} \kappa(y)$ by Remark~\ref{rem:E-ass}(b), which contradicts the first condition in (B1).
\end{proof}


\section{Examples}
\label{sec:examples}

We illustrate the results with five examples. Example~\ref{ex:logistic} is a regular case, where both problems are solved by barrier policies and the values converge in the Abelian sense. The remaining examples illustrate what can happen when one of the conditions fails: (D2) in Example~\ref{ex:counter}, (D1) in Example~\ref{ex:Allee}, (E1) in Example~\ref{ex:CIR}, and Assumption~\ref{Ass:E0} in Example~\ref{ex:BM}.

\begin{example}[Logistic diffusion: the regular case] \label{ex:logistic}
    For this classical example, see e.g. \cite{AlvarezShepp1998, AlvarezHening2022}. It illustrates the case in which both problems are solved by barrier policies, and the discounted barriers and values converge to their ergodic counterparts.
    
    Let $\I = (0, \infty)$, $b(x) = x(1-x)$ and $\sigma(x) = x$. In this case $S'(x)=x^{-2}e^{2x}$ and $m'(x)=2e^{-2x}$, and so $S(0+)=-\infty$ and $M(y)=1-e^{-2y}$. The boundary $0$ is natural and $\infty$ is entrance. Thus Assumptions~\ref{Ass:X}, \ref{Ass:boundary}, \ref{Ass:E0} and \ref{Ass:E2} hold.
    
    \smallskip
    {\it Ergodic problem.} Here $\kappa(y) = y^2/(e^{2y}-1)$, and $b$ is strictly increasing on $(0, \frac{1}{2}]$ and strictly decreasing on $[\frac{1}{2},\infty)$, with the limit $b(x) \to - \infty$ as $x \to \infty$. Hence, by Corollary~\ref{cor:E-single-peaked}, the optimal barrier $y_0 \in(\frac{1}{2},1)$ is the unique positive solution of $y = 1 - e^{-2y}$. We find numerically that $y_0 \approx 0.79681$ and $\beta = b(y_0) \approx 0.16190$.
    
    \smallskip
    {\it Discounted problem.} The increasing fundamental solution is $\psi_r(x) = x^{\alpha_r}\, {}_1F_1(\alpha_r; 2 \alpha_r+2; 2x)$, where $\alpha_r = \frac{1}{2}(\sqrt{1+8r}-1)$ and ${}_1F_1$ is Kummer's confluent hypergeometric function of the first kind. For $r \in (0,1)$, $\theta_r(x) = x(1-x)-rx$ is strictly concave with maximum at $\frac{1-r}{2}$. Moreover, $\theta_r(0+)=0$ and $\theta_r(x)\to-\infty$ as $x\to\infty$. Thus Corollary~\ref{cor:D-single-peaked} can be used with $\hat{x}_r=\frac{1-r}{2}$ and $\bar{x}_r=1-r$: the optimal barrier $y^*_r$ is the unique zero of $\psi_r''$, and $y^*_r \in (\frac{1-r}2,1-r)$. For $r \geq 1$ we have $\theta_r(x) \leq 0$ for all $x \in \I$, so immediate liquidation is optimal by Proposition~\ref{prop:liquidation}.
    
    \smallskip
    {\it Abelian limit.} Since $\kappa(0+)=\kappa(\infty-)=0<\kappa(y_0)$, condition (B1) of Theorem~\ref{thm:Abelian-barriers} holds, and (B2) holds for every $r \in (0,1)$. Hence $y^*_r \to y_0$ by Theorem~\ref{thm:Abelian-barriers}, and $rV_r \to \beta$ uniformly on compact subsets of $(0,\infty)$ by Theorem~\ref{thm:Abelian} (see Table~\ref{tab:logistic}).
\end{example}

\begin{table}[ht]
    \centering
    \small
    \begin{tabular}{ccccccc}
        \toprule
        $r$ & $0.5$ & $0.2$ & $0.1$ & $0.05$ & $0.01$ & $0.001$\\
        \midrule
        $y^*_r$ & $0.3527$ & $0.5969$ & $0.6903$ & $0.7413$ & $0.7852$ & $0.7956$\\
        $rV_r(0.5)$ & $0.3019$ & $0.2212$ & $0.1945$ & $0.1795$ & $0.1657$ & $0.1623$\\
        \bottomrule
    \end{tabular}
    \caption{Example~\ref{ex:logistic}: discounted optimal barriers and values. The ergodic barrier and value are $y_0\approx0.7968$ and $\beta \approx 0.1619$.}
    \label{tab:logistic}
\end{table}

\begin{figure}[ht]
    \centering
    \includegraphics[width=0.95\textwidth]{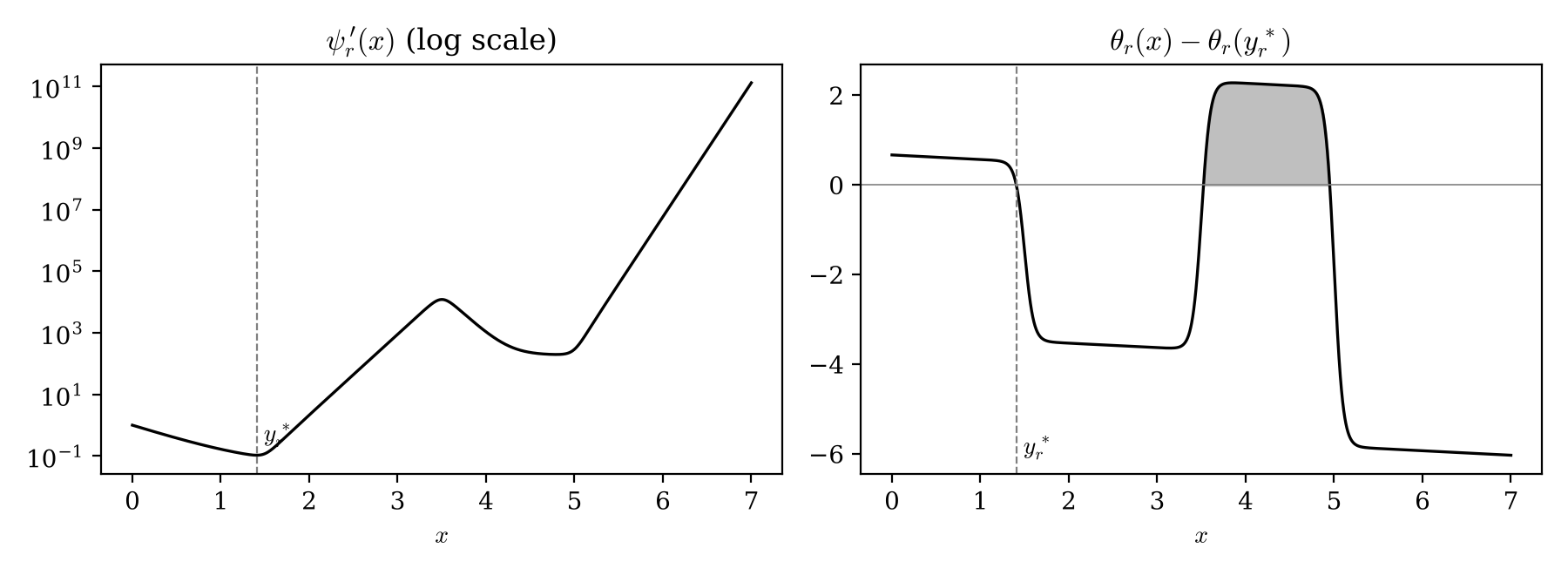}
    \caption{Example~\ref{ex:counter}. Left: $\psi_r'$ on a logarithmic scale, with the global minimum at $y^* \approx 1.4059$. Right: $\theta_r(x) - \theta_r(y^*)$. The shaded region is where (D2) fails.}
    \label{fig:counter}
\end{figure}

\begin{example}[(D1) does not imply (D2)] \label{ex:counter}
    This example shows that condition (D2) cannot be dropped in Theorem~\ref{thm:D}: $\psi_r'$ can have a unique global minimiser $y^*$, but the barrier policy at $y^*$ is not optimal for all $x \in \I$. Let $\I = (0, \infty)$, $\sigma(x) = 1$, $r = 0.1$, let $0$ be regular and killing, and let
    \begin{equation*}
        b(x) = 1-4s(x;1.5)+6s(x;3.5)-8s(x;5), \quad s(x;a) := \tfrac{1}{2}\big(1+\tanh \big( 10(x-a) \big) \big).
    \end{equation*}
    Then the drift $b$ is smooth and bounded, and $b(x) \to -5$ as $x \to \infty$. Thus $\infty$ is natural and Assumptions~\ref{Ass:X} and \ref{Ass:boundary} hold. The drift is moderately positive near $0$, then negative for a while, and then very positive again around $x \approx 4$. We computed $\psi_r$ numerically using the normalisation $\psi_r(0)=0$ and $\psi_r'(0)=1$. As shown in Figure~\ref{fig:counter}, $\psi_r'$ has two local minima, at $y^* \approx 1.4059$, where $\psi_r'(y^*) \approx 0.1056$, and at $\approx 4.7936$, where $\psi_r' \approx 197.85$. Thus (D1) holds with the unique global minimiser $y^*$. However, $\theta_r(y) - \theta_r(y^*)$ is strictly positive (approximately) for $y \in (3.52, 4.95)$. Thus (D2) fails and Theorem~\ref{thm:D} implies that the barrier policy is not optimal for all $x \in \I$.
\end{example}

\begin{example}[Logistic diffusion with an Allee effect: (D1) fails at the boundary] \label{ex:Allee}
    This example shows that (D1) can fail because the infimum of $\psi_r'$ is approached at $\fl$. The optimal policy then combines immediate liquidation for small values of the state with a barrier for large state values. This example is from \cite{Alvarez1998}, so we only explain how it fits the present framework. 
    
    Let $\I=(0,\infty)$, $\sigma(x)=\sigma x$ and
    \begin{equation*}
        b(x) = \rho x(x-c)(K-x),\quad 0<c<K, \, \rho > 0.
    \end{equation*}
    The scale density is $S'(x)=x^{2\rho cK/\sigma^2}\exp\big( \rho(x^2-2(K+c)x)/\sigma^2 \big)$, the boundary $0$ is natural, and $\infty$ is entrance. Thus Assumptions~\ref{Ass:X} and \ref{Ass:boundary} hold. We take $\rho=5$, $c=0.2$, $K=1$, $\sigma=0.3$ and $r=0.05$.

    \smallskip
    {\it Failure of (D1).} Since $0$ is natural, $\psi_r^+(0)=0$ by \eqref{Eq:psi-boundary}, and $S'(0+)=0$ by the definition of $S'$. Hence $\psi_r'(x) = S'(x) \cdot \psi_r'(x)/S'(x) \to 0$ as $x \downarrow 0$, and so the infimum $0$ of $\psi_r' > 0$ is not attained. Theorem~\ref{thm:D} thus shows that no barrier policy is optimal for every $x \in \I$.
    
    \smallskip
    {\it The optimal policy.} By \cite[Theorem~2]{Alvarez1998}, there are two thresholds $0<z^*<y^*<K$ such that it is optimal to liquidate the state whenever it is at most $z^*$, not to act on $(z^*,y^*)$, and to reflect at $y^*$. Numerically, $z^* \approx 0.096$ and $y^* \approx 0.738$.  Intuitively, this is explained by the shape of the net appreciation rate
    \[
        \theta_r(x)=x\big(\rho(x-c)(K-x)-r\big),
    \]
    which is first negative on $(0, 0.21)$, then positive on $(0.21, 0.99)$, and then negative on $(0.99, \infty)$. Small enough values of the state are therefore not worth keeping as they might not recover.
\end{example}

\begin{example}[Cox–Ingersoll–Ross (CIR) process: (E1) fails] \label{ex:CIR}
    This example shows that (E1) can fail because the supremum of $\kappa$ is approached at $\fl$. The ergodic value is then attained by barriers that decrease to $\fl$ over time and no optimal policy exists for (D). However, the values still converge in the Abelian limit although neither problem is solved by a barrier policy.
    
    Let $\I = (0,\infty)$, $b(x) = a - \delta x$ and $\sigma(x) = \sigma \sqrt{x}$, where $a, \delta, \sigma > 0$ and $2 a \geq \sigma^2$. Define $\rho := 2a/\sigma^2 \geq 1$ and $k := 2\delta/\sigma^2$. Then $S'(x) = x^{-\rho}e^{kx}$, $m'(x) = \frac2{\sigma^2} x^{\rho-1}e^{-kx}$, $0$ is entrance and $\infty$ is natural. Thus Assumptions~\ref{Ass:X}, \ref{Ass:boundary}, \ref{Ass:E0} and \ref{Ass:E2} hold.
    
    \smallskip
    {\it Ergodic problem.} By Lemma~\ref{lem:kappa-average}, $\kappa(y)$ is the average of $b$ over $(0,y)$ with respect to the speed measure $m$. As $b$ is strictly decreasing, this gives $\kappa(y)>b(y)$, so that $\kappa' < 0$ by \eqref{Eq:kappaprime}. Moreover, $\kappa(0+) = b(0+) = a$ and, since $S'(y)\to\infty$ and $M(y)\to m((0,\infty))<\infty$, $\kappa(y)=1/(S'(y)M(y)) \to 0$ as $y \to \infty$. Thus $\kappa$ is strictly decreasing from $a$ to $0$. Hence (E1) fails, and no barrier policy can be optimal. However, $\beta = a = \sup_\I \kappa$, in line with Theorem~\ref{thm:Abelian}(ii). Indeed, taking $v(x) = x$ and $\lambda = a$ in Lemma~\ref{lem:verification-E} gives $\beta \leq a$. This value can be attained by time-dependent barriers that decrease to $0$ over time. Fix $\hat{y} > 0$ and let $\nu^\downarrow$ follow the barrier policy at $y_j := 2^{-j} \hat{y}$ on each interval $[j, j+1)$, $j \in \{0, 1, 2, \dots\}$. Then the stock stays positive and $X^{\nu^\downarrow}_t \leq y_j$ on $[j, j+1)$. Thus $X^{\nu^\downarrow}_T \leq \hat{y}$ and $\int_0^T X^{\nu^\downarrow}_t \, dt \leq \sum_j y_j = 2 \hat{y}$. Taking expectations in \eqref{Eq:controlled}, where the stochastic integral has zero mean since its integrand is bounded, we obtain
    \begin{equation*}
        \E_x\big[\nu^\downarrow_T\big] = x - \E_x\big[X^{\nu^\downarrow}_T\big] + aT - \delta \, \E_x\Big[\int_0^T X^{\nu^\downarrow}_t \, dt\Big] \geq a T - (1 + 2\delta) \hat{y}.
    \end{equation*}
    Hence $J_E(x; \nu^\downarrow) = a = \beta(x)$.
    
    \smallskip
    {\it Discounted problem.} The increasing fundamental solution is $\psi_r(x) = {}_1F_1(r/\delta; \rho; kx)$, where ${}_1F_1$ is Kummer's confluent hypergeometric function of the first kind. Since $0$ is entrance, $\psi_r(0+) \in (0, \infty)$ and $\psi_r^+(0) = 0$ by \eqref{Eq:psi-boundary}. Because $S'(0+) = \infty$, \eqref{Eq:Q} gives $Q_r(0+) = \lim_{x \downarrow 0} \big( r \psi_r(x) - b(x) \psi_r'(x) \big) / S'(x) = 0$, while $Q_r' = (\delta + r) \psi_r' / S' > 0$ by \eqref{Eq:Qprime}. Hence $Q_r > 0$ and thus also $\psi_r'' > 0$ on $(0, \infty)$. Furthermore, by \eqref{Eq:psiprime},
    \begin{equation*}
        \psi_r'(x) = r S'(x) \int_0^x \psi_r(z) \, m(dz) = \frac{2 r}{\sigma^2} \, x^{-\rho} e^{k x} \int_0^x \psi_r(z) \, z^{\rho - 1} e^{-k z} \, dz \to \frac{2 r}{\sigma^2 \rho} = \frac{r}{a} \quad \text{as } x \downarrow 0 .
    \end{equation*}
    Thus $\psi_r'$ is strictly increasing, its infimum is only approached as $y \downarrow 0$, and no barrier policy can be optimal by Theorem~\ref{thm:D}. Moreover, $V_r(x) = x+a/r$, and no optimal policy exists in this case. Indeed, $V(x):=x+a/r$ satisfies $V \geq 0$, $V' = 1$ and $(\mathcal{G}-r)V = -(\delta+r)x\leq0$, and thus $V_r \leq V$ by Lemma~\ref{lem:verification-D}. Conversely, for $y < x$, Lemma~\ref{lem:barrier-D} gives $V_r(x) \geq V^{(y)}(x) = x-y+\psi_r(y)/\psi_r'(y) \to x + a/r$ as $y\downarrow 0 $. If now $\nu \in \A$ were optimal, It\^o's formula applied to $e^{-rt}V(X^\nu_t)$ would give $J_r(x; \nu) \leq V(x) - (\delta + r) \E_x\big[\int_0^{\tau^\nu} e^{-rt}X^\nu_t \, dt \big]$, which implies that $\tau^\nu=0$ a.s. This corresponds to immediate liquidation, which has value $x < V(x)$. In other words, the supremum corresponds to keeping the stock empty and harvesting the immigration, which is not admissible.
    
    \smallskip
    {\it Abelian limit.} We have $rV_r(x)= rx + a \to a=\beta$, in line with Theorem~\ref{thm:Abelian}(ii), although no barrier policy is optimal for (D) or (E).
\end{example}

\begin{example}[Brownian motion with drift killed at 0: Assumption~\ref{Ass:E0} fails] \label{ex:BM}
    This example shows the role of Assumption~\ref{Ass:E0}. In this example the lower boundary is attracting, and hence every barrier policy has zero ergodic yield. The ergodic value is still positive, but it depends on the initial state. In the discounted case the barriers escape to infinity when $r \downarrow 0$, but the values still converge.
    
    Let $\I=(0,\infty)$, $b(x) = \mu > 0$ and $\sigma(x) = \sigma > 0$. Then $0$ is regular and we further assume that it is killing. Denote $\gamma:= 2\mu/\sigma^2$.
    
    \smallskip
    {\it Discounted problem.} In this case $\psi_r(x) = e^{\gamma_+x} - e^{\gamma_-x}$, where $\gamma_-< 0 <\gamma_+$ are the roots of $\frac{\sigma^2}2z^2+\mu z - r = 0$, and the barrier policy at
    \begin{equation*}
        y^*_r=\frac{2}{\gamma_+-\gamma_-} \, \ln\frac{|\gamma_-|}{\gamma_+}>0
    \end{equation*}
    is optimal \cite{JeanblancShiryaev1995, AsmussenTaksar1997, GerberShiu2004}. This also follows from Corollary~\ref{cor:D-single-peaked}.
    
    \smallskip
    {\it Ergodic problem.} Since $S(0+)>-\infty$, Assumption~\ref{Ass:E0} fails, and the ergodic yield of every barrier policy vanishes by Remark~\ref{rem:E-ass}(a). Nevertheless,
    \begin{equation} \label{Eq:beta-BM}
        \beta(x) = \mu \big( 1-e^{-\gamma x} \big), \quad x > 0.
    \end{equation}
    Indeed, let $\nu \in \A$ and $X^0_t := x + \mu t + \sigma W_t$. Since $X^\nu = X^0 - \nu \geq 0$ before $\tau^\nu$, we have $\nu_T \leq x + \mu(T \wedge \tau^\nu)+\sigma W_{T \wedge \tau^\nu}$. Then optional stopping and dominated convergence give $J_E(x;\nu) \leq \mu\, \P_x(\tau^\nu = \infty) \leq \mu\,\P_x(\tau^0=\infty) = \mu(1-e^{-\gamma x})$. Conversely, for $n > x$ and $q \in (0, \mu)$, consider the policy that does not act before the state reaches $n$ and then controls with the constant push rate $q$ (corresponding to a drift $\mu - q$). Since the state reaches $n$ before $0$ with probability $(1-e^{-\gamma x})/(1-e^{-\gamma n})$ and never reaches $0$ after that with probability $1-e^{-2(\mu-q)n/\sigma^2}$, this policy has the ergodic yield
    \begin{equation*}
        q \, \frac{1-e^{-\gamma x}}{1-e^{-\gamma n}}\,\Big(1-e^{-2(\mu-q)n/\sigma^2}\Big).
    \end{equation*}
    This yield converges to $\beta(x)$ as $n \to \infty$ and $q \uparrow \mu$ with $(\mu-q)n \to \infty$.
    
    \smallskip
    {\it Abelian limit.} As $r \downarrow 0$, $\gamma_+ = r/\mu+O(r^2)$ and $\gamma_- = -\gamma-r/\mu+O(r^2)$. Consequently,
    \begin{equation*}
        y^*_r = \frac{\sigma^2}{\mu} \ln \frac{1}{r}+O(1) \to \infty, \quad \psi_r'(y^*_r) = \frac{r}{\mu} \big(1+o(1)\big), \quad \psi_r(x) \to 1 - e^{-\gamma x}, \quad \text{as } r \downarrow 0.
    \end{equation*}
    Hence, for each $x > 0$ and sufficiently small $r$, we have $rV_r(x) = r\psi_r(x)/\psi_r'(y^*_r) \to \beta(x)$ as $r \downarrow 0$ (see Table~\ref{tab:BM}).
\end{example}

\begin{table}[ht]
    \centering
    \small
    \begin{tabular}{lccccc}
    \toprule
    $r$ & $10^{-1}$ & $10^{-2}$ & $10^{-3}$ & $10^{-4}$ & $10^{-5}$\\
    \midrule
    $y^*_r$ & $2.820$ & $5.256$ & $7.594$ & $9.903$ & $12.206$\\
    $rV_r(1)$ & $0.7481$ & $0.8314$ & $0.8593$ & $0.8639$ & $0.8646$\\
    \bottomrule
    \end{tabular}
    \caption{Example~\ref{ex:BM} with $\mu = \sigma = 1$: the barriers of the discounted problem approach infinity, but $rV_r(1)$ still converges to $\beta(1) = 1-e^{-2} \approx 0.8647$.}
    \label{tab:BM}
\end{table}

\section*{Acknowledgements}

The author is grateful to Erik Ekström for helpful discussions and for pointing out a version of Example~\ref{ex:BM}. The work of Harto Saarinen was supported by the OP Research Foundation Grant 20240114. 

AI was used to simplify the proofs of Theorems~\ref{thm:E} and \ref{thm:Abelian-barriers}, and to construct the exact shape of the function used in Example~\ref{ex:counter}. It was also used to review the proofs, grammar and code before submission. The author carefully checked each suggestion before incorporating it into the paper. The author assumes responsibility for all content.

\bibliographystyle{plain}
\bibliography{bibliography}

@article{AlbrecherThonhauser2009,
  author  = {Albrecher, H. and Thonhauser, S.},
  title   = {Optimality results for dividend problems in insurance},
  journal = {RACSAM Rev. R. Acad. Cienc. Exactas F\'is. Nat. Ser. A Mat.},
  volume  = {103},
  number  = {2},
  pages   = {295--320},
  year    = {2009}
}

@article{AlvarezShepp1998,
  author  = {Alvarez, L. H. R. and Shepp, L. A.},
  title   = {Optimal harvesting of stochastically fluctuating populations},
  journal = {J. Math. Biol.},
  volume  = {37},
  number  = {2},
  pages   = {155--177},
  year    = {1998}
}

@article{Alvarez1998,
  author  = {Alvarez, L. H. R.},
  title   = {Optimal harvesting under stochastic fluctuations and critical depensation},
  journal = {Math. Biosci.},
  volume  = {152},
  number  = {1},
  pages   = {63--85},
  year    = {1998}
}

@article{Alvarez2000,
  author  = {Alvarez, L. H. R.},
  title   = {Singular stochastic control in the presence of a state-dependent yield structure},
  journal = {Stochastic Process. Appl.},
  volume  = {86},
  number  = {2},
  pages   = {323--343},
  year    = {2000}
}

@article{Alvarez2001,
  author  = {Alvarez, L. H. R.},
  title   = {Singular stochastic control, linear diffusions, and optimal stopping: a class of solvable problems},
  journal = {SIAM J. Control Optim.},
  volume  = {39},
  number  = {6},
  pages   = {1697--1710},
  year    = {2001}
}

@misc{Alvarez2018,
  author       = {Alvarez, L. H. R.},
  title        = {A class of solvable stationary singular stochastic control problems},
  howpublished = {Preprint, arXiv:1803.03464},
  year         = {2018}
}

@article{AlvarezHening2022,
  author  = {Alvarez, L. H. R. and Hening, A.},
  title   = {Optimal sustainable harvesting of populations in random environments},
  journal = {Stochastic Process. Appl.},
  volume  = {150},
  pages   = {678--698},
  year    = {2022}
}

@article{AsmussenTaksar1997,
  author  = {Asmussen, S. and Taksar, M.},
  title   = {Controlled diffusion models for optimal dividend pay-out},
  journal = {Insurance Math. Econom.},
  volume  = {20},
  number  = {1},
  pages   = {1--15},
  year    = {1997}
}

@article{Avanzi2009,
  author  = {Avanzi, B.},
  title   = {Strategies for dividend distribution: a review},
  journal = {N. Am. Actuar. J.},
  volume  = {13},
  number  = {2},
  pages   = {217--251},
  year    = {2009}
}

@article{AvramPalmowskiPistorius2007,
  author  = {Avram, F. and Palmowski, Z. and Pistorius, M. R.},
  title   = {On the optimal dividend problem for a spectrally negative {L}\'evy process},
  journal = {Ann. Appl. Probab.},
  volume  = {17},
  number  = {1},
  pages   = {156--180},
  year    = {2007}
}

@article{AvramPalmowskiPistorius2015,
  author  = {Avram, F. and Palmowski, Z. and Pistorius, M. R.},
  title   = {On {G}erber--{S}hiu functions and optimal dividend distribution for a {L}\'evy risk process in the presence of a penalty function},
  journal = {Ann. Appl. Probab.},
  volume  = {25},
  number  = {4},
  pages   = {1868--1935},
  year    = {2015}
}

@article{BayraktarEgami2008,
  author  = {Bayraktar, E. and Egami, M.},
  title   = {An analysis of monotone follower problems for diffusion processes},
  journal = {Math. Oper. Res.},
  volume  = {33},
  number  = {2},
  pages   = {336--350},
  year    = {2008}
}

@book{BorodinSalminen,
  author    = {Borodin, A. N. and Salminen, P.},
  title     = {Handbook of {B}rownian Motion -- Facts and Formulae},
  edition   = {2nd},
  publisher = {Birkh\"auser},
  address   = {Basel},
  year      = {2002}
}

@article{GerberShiu2004,
  author  = {Gerber, H. U. and Shiu, E. S. W.},
  title   = {Optimal dividends: analysis with {B}rownian motion},
  journal = {N. Am. Actuar. J.},
  volume  = {8},
  number  = {1},
  pages   = {1--20},
  year    = {2004}
}

@article{JackZervos2006,
  author  = {Jack, A. and Zervos, M.},
  title   = {A singular control problem with an expected and a pathwise ergodic performance criterion},
  journal = {J. Appl. Math. Stoch. Anal.},
  volume  = {2006},
  pages   = {Art. ID 82538},
  year    = {2006}
}

@article{JeanblancShiryaev1995,
  author  = {Jeanblanc-Picqu\'e, M. and Shiryaev, A. N.},
  title   = {Optimization of the flow of dividends},
  journal = {Russian Math. Surveys},
  volume  = {50},
  number  = {2},
  pages   = {257--277},
  year    = {1995}
}

@article{Karatzas1983,
  author  = {Karatzas, I.},
  title   = {A class of singular stochastic control problems},
  journal = {Adv. Appl. Probab.},
  volume  = {15},
  number  = {2},
  pages   = {225--254},
  year    = {1983}
}

@book{KarlinTaylor1981,
  author    = {Karlin, S. and Taylor, H. M.},
  title     = {A Second Course in Stochastic Processes},
  publisher = {Academic Press},
  address   = {New York},
  year      = {1981}
}

@article{KunwaiEtAl2022,
  author  = {Kunwai, K. and Xi, F. and Yin, G. and Zhu, C.},
  title   = {On an ergodic two-sided singular control problem},
  journal = {Appl. Math. Optim.},
  volume  = {86},
  pages   = {Paper No. 26},
  year    = {2022}
}

@article{LempaSaarinen2022,
  author  = {Saarinen, H. and Lempa, J.},
  title   = {A note on asymptotics between singular and constrained control problems of one-dimensional diffusions},
  journal = {Acta Appl. Math.},
  volume  = {181},
  year    = {2022}
}

@article{LiangLiuZervos2025,
  author  = {Liang, G. and Liu, Z. and Zervos, M.},
  title   = {Singular stochastic control problems motivated by the optimal sustainable exploitation of an ecosystem},
  journal = {SIAM J. Control Optim.},
  volume  = {63},
  number  = {3},
  pages   = {2029--2052},
  year    = {2025}
}

@article{Loeffen2008,
  author  = {Loeffen, R. L.},
  title   = {On optimality of the barrier strategy in de {F}inetti's dividend problem for spectrally negative {L}\'evy processes},
  journal = {Ann. Appl. Probab.},
  volume  = {18},
  number  = {5},
  pages   = {1669--1680},
  year    = {2008}
}

@article{LunguOksendal1997,
  author  = {Lungu, E. M. and {\O}ksendal, B.},
  title   = {Optimal harvesting from a population in a stochastic crowded environment},
  journal = {Math. Biosci.},
  volume  = {145},
  number  = {1},
  pages   = {47--75},
  year    = {1997}
}

@article{ShreveLehoczkyGaver1984,
  author  = {Shreve, S. E. and Lehoczky, J. P. and Gaver, D. P.},
  title   = {Optimal consumption for general diffusions with absorbing and reflecting barriers},
  journal = {SIAM J. Control Optim.},
  volume  = {22},
  number  = {1},
  pages   = {55--75},
  year    = {1984}
}

@article{Weerasinghe2002,
  author  = {Weerasinghe, A.},
  title   = {Stationary stochastic control for {I}t\^o processes},
  journal = {Adv. Appl. Probab.},
  volume  = {34},
  number  = {1},
  pages   = {128--140},
  year    = {2002}
}

@article{Weerasinghe2007,
  author  = {Weerasinghe, A.},
  title   = {An {A}belian limit approach to a singular ergodic control problem},
  journal = {SIAM J. Control Optim.},
  volume  = {46},
  number  = {1},
  pages   = {714--737},
  year    = {2007}
}

@book{Protter2005,
  author    = {Protter, P. E.},
  title     = {Stochastic Integration and Differential Equations},
  edition   = {2nd},
  publisher = {Springer},
  address   = {Berlin},
  year      = {2005}
}

@misc{Matomaki2015,
  author       = {Matom{\"a}ki, P.},
  title        = {Optimal stopping and control near boundaries},
  howpublished = {Preprint, arXiv:1308.2478v3},
  year         = {2015}
}

@article{JuncaMorenoFrancoPerez2024,
  author  = {Junca, M. and Moreno-Franco, H. A. and P{\'e}rez, J.-L.},
  title   = {An optimal multibarrier strategy for a singular stochastic control problem with a state-dependent reward},
  journal = {Appl. Math. Optim.},
  volume  = {90},
  year    = {2024},
  note    = {Article 37}
}

@article{Ludwig1980,
  author = {Ludwig, D.},
  title = {Harvesting strategies for a randomly fluctuating population},
  journal = {Journal du Conseil},
  volume = {39},
  pages = {168--174},
  year = {1980},
}

@article{AlvarezMatomaki2017,
  author  = {Alvarez, L. H. R. and Matom{\"a}ki, P.},
  title   = {Expected supremum representation of the value of a singular stochastic control problem},
  journal = {SIAM J. Control Optim.},
  volume  = {55},
  number  = {6},
  pages   = {3908--3927},
  year    = {2017},
  doi     = {10.1137/15M1034957}
}

@article{Ferrari2019,
  author  = {Ferrari, G.},
  title   = {On a class of singular stochastic control problems for reflected diffusions},
  journal = {J. Math. Anal. Appl.},
  volume  = {473},
  number  = {2},
  pages   = {952--979},
  year    = {2019},
  doi     = {10.1016/j.jmaa.2019.01.004}
}

@article{Jonsson2024,
  author  = {Jonsson, A.},
  title   = {On singular control of reflected diffusions},
  journal = {Electron. Commun. Probab.},
  volume  = {29},
  year    = {2024},
  note    = {Paper No. 49},
}

@misc{EkströmMataSaarinen2026,
  author       = {Ekström, E. and Mata, D. and Saarinen, H.},
  title        = {Resource Extraction from a Stochastic Population with Harvesting Quotas},
  howpublished = {Preprint, arXiv:2608.17778},
  year         = {2026}
}

\end{document}